\documentclass[11pt]{amsart}
\usepackage[a4paper,margin=28mm]{geometry}
\usepackage[T1]{fontenc}
\usepackage{lmodern}
\usepackage{amssymb,mathtools}
\usepackage{microtype}
\usepackage{booktabs}
\usepackage{enumitem}
\usepackage{tikz}
\usepackage{xcolor}
\usepackage{xurl}
\usepackage{hyperref}
\hypersetup{
  pdfauthor={Santiago Pineda Montoya, Edisson Gallego Gonz\'alez, Jaiberth Porras Barrera, Johan Heriberto R\'ua Mu\~noz},
  pdftitle={Persistence Fibers of Connected Graphs Can Have Arbitrarily High Homology},
  pdfkeywords={persistent homology; inverse problems; persistence fiber; graphs; order complexes; Moebius band},
  colorlinks=true,linkcolor=red!75!black,citecolor=blue!80!black,urlcolor=blue!80!black}
\numberwithin{equation}{section}
\setlist[enumerate,1]{label=\textup{(\roman*)},leftmargin=*,widest=iii,itemsep=2pt,topsep=4pt}

\newtheorem{theorem}{Theorem}[section]
\newtheorem{lemma}[theorem]{Lemma}
\newtheorem{proposition}[theorem]{Proposition}
\newtheorem{corollary}[theorem]{Corollary}
\newtheorem{mainthm}{Theorem}

\theoremstyle{definition}
\newtheorem{definition}[theorem]{Definition}
\newtheorem{construction}[theorem]{Construction}
\newtheorem{example}[theorem]{Example}
\theoremstyle{remark}
\newtheorem{remark}[theorem]{Remark}

\newcommand{\R}{\mathbb R}
\newcommand{\Z}{\mathbb Z}
\newcommand{\F}{\mathbb F}
\newcommand{\kk}{\Bbbk}
\newcommand{\PH}{\mathrm{PH}}
\newcommand{\Filt}{\mathrm{Filt}}
\newcommand{\Low}{\mathrm{Low}}
\newcommand{\cA}{\mathcal A}
\newcommand{\cF}{\mathcal F}
\newcommand{\cS}{\mathcal S}
\newcommand{\Ghat}{\widehat G}
\DeclareMathOperator{\rk}{rank}
\DeclareMathOperator{\coker}{coker}
\DeclareMathOperator{\sd}{sd}

\begin{document}

\title[Persistence fibers of graphs]{Persistence Fibers of Connected Graphs Can Have Arbitrarily High Homology}

\author[S. Pineda Montoya]{Santiago Pineda Montoya}
\address{Universidad Nacional de Colombia, Sede Medell\'in, Medell\'in, Colombia}
\email{sapinedamo@unal.edu.co}
\author[E. Gallego Gonz\'alez]{Edisson Gallego Gonz\'alez}
\address{Universidad EAFIT, Medell\'in, Colombia}
\email{egalleg8@eafit.edu.co}
\author[J. Porras Barrera]{Jaiberth Porras Barrera}
\address{Universidad Nacional de Colombia, Sede Leticia, Leticia, Amazonas, Colombia}
\email{jporras@unal.edu.co}
\author[J. H. R\'ua Mu\~noz]{Johan Heriberto R\'ua Mu\~noz}
\address{Universidad de Antioquia, Medell\'in, Colombia}
\email{heriberto.rua@udea.edu.co}
\thanks{Corresponding author: Santiago Pineda Montoya (sapinedamo@unal.edu.co).}
\date{1 December 2026}

\begin{abstract}
Leygonie and Henselman-Petrusek conjectured, on the basis of computer experiments, that for a graph the fiber of the persistence map over any barcode has trivial homology above degree one. For every $r\ge1$ we give a connected planar graph with $3r$ vertices and maximum degree at most three, and a barcode whose fiber is homeomorphic to the product of $r$ closed M\"obius bands. The fiber is homotopy equivalent to the $r$-torus, so its integral homology in degree $r$ is $\Z$; for $r=2$ the graph has six vertices. The barcode forces each connecting edge to enter the filtration at one prescribed time, and the fiber splits as a product of single-cycle fibers, which are identified combinatorially. Subdividing the connecting edges gives lower-star fibers homeomorphic to $r$-tori. For an explicit family of barcodes with pairwise distinct finite endpoints, the fiber over a tree $\Gamma$ of $r$ cycles has exactly $c(\Gamma)\,r!$ connected components, each homotopy equivalent to the $r$-torus; the number $c(\Gamma)$ counts the vertex orderings of $\Gamma$ with connected initial segments and is given by a hook-length formula. For the barcode of their Conjecture~1, by contrast, the fiber over a connected graph is homotopy equivalent to the graph.
\end{abstract}

\maketitle

\section{Introduction}\label{sec:intro}

Persistent homology turns a filter $f$ on a finite simplicial complex $K$, that is, an order-preserving function from the simplices of $K$ to $\R$, into a barcode $\PH(f)$: one multiset of intervals for each homology degree, recording when homology classes of the sublevel complexes appear and disappear. Different filters can have the same barcode, and the fiber $\PH^{-1}(D)$ over a barcode $D$ measures what the barcode forgets. Leygonie and Tillmann proved that this fiber is the underlying space of a finite polyhedral complex~\cite{LT}, and Leygonie and Henselman-Petrusek turned that structure into an algorithm and computed the homology of fibers for a collection of small complexes~\cite{LHP}. For graphs, those computations suggested a strong restriction on the topology of fibers.

\subsection{The statement under test}\label{ssec:statement}
The question is whether a fiber over a graph can carry homology in degrees above one. In the experiments of~\cite{LHP}, every fiber over a graph had vanishing homology above degree one; the graphs computed there are trees, subdivided circles with dangling edges, and graphs homotopy equivalent to a wedge of two circles. On this basis the authors conjectured that, when $K$ is a graph, $\PH^{-1}(D)$ has trivial homology in every degree greater than one, and contrasted this with the $2$-skeleton of the $3$-simplex, where they found fibers with homology in degree three. The statement is the unnumbered conjecture in the paragraph that precedes Conjecture~1 in the subsection on simplicial complexes of~\cite{LHP} (Section~6.1 in the journal's online numbering, Section~5.1 of arXiv:2110.14676v1). Conjecture~1 of~\cite{LHP} is a different statement, about a special barcode $D^K$ without finite intervals; it is discussed in Section~\ref{sec:special}. The conventions used below are those of~\cite{LHP}: filters assign values to all simplices, persistence is ordinary sublevel-set persistence over a field, infinite intervals are kept, and intervals of length zero are not recorded (Section~\ref{sec:prelim}).

\subsection{Main results}\label{ssec:main}
Three results are proved. Each describes a complete fiber, not a subspace of it.

\subsubsection*{1. Trees of cycles}
Let $r\ge1$ and let $C_1,\dots,C_r$ be pairwise vertex-disjoint cycles, each a graph with at least three vertices, as many edges, and no $2$-simplices. Let $\Gamma$ be a tree with vertex set $[r]=\{1,\dots,r\}$. For every edge $\{i,j\}$ of $\Gamma$ add one edge, called a \emph{bridge}, between a vertex of $C_i$ and a vertex of $C_j$. The resulting connected graph is denoted $G_\Gamma$ (Construction~\ref{con:tree}); the choice of attachment vertices is fixed and suppressed from the notation. For each fiber under consideration, filters take values in a compact interval $I\subset\R$, fixed for that fiber and containing all finite endpoints of its barcode; $I$ may depend on the barcode, for instance on $r$. Persistence is computed over a fixed field $\kk$. For real numbers $a<b<d$ in $I$, let $D^{(r)}=D^{(r)}(a,b,d)$ be the barcode
\begin{equation}\label{eq:Dr}
D^{(r)}_0=\{[a,\infty)\}\sqcup(r-1)\{[a,d)\},\qquad D^{(r)}_1=r\{[b,\infty)\},\qquad D^{(r)}_q=\varnothing\ (q\ge2),
\end{equation}
where $m\{J\}$ denotes $m$ copies of the interval $J$. For a cycle $C$ and $a<b$, write $X_C(a,b)$ for the fiber of $C$ over the barcode $D(a,b)$ with the single interval $[a,\infty)$ in degree zero and the single interval $[b,\infty)$ in degree one. A subscript on $\PH^{-1}$ names the complex on which the filters live.

\begin{mainthm}[Trees of cycles]\label{thm:A}
For every field $\kk$ used for persistence, restriction of filters to the cycles is a homeomorphism
\[
\PH^{-1}_{G_\Gamma}\bigl(D^{(r)}\bigr)\xrightarrow{\ \cong\ }\prod_{i=1}^r X_{C_i}(a,b),
\]
and every bridge has value $d$ on the whole fiber. Consequently $\PH^{-1}_{G_\Gamma}(D^{(r)})\simeq(S^1)^r$ and
\[
H_q\bigl(\PH^{-1}_{G_\Gamma}(D^{(r)});\Z\bigr)\cong\Z^{\binom rq}\quad(0\le q\le r),\qquad H_q=0\quad(q>r).
\]
If every $C_i$ has three vertices, the fiber is homeomorphic to $M^r$, where $M$ is the closed M\"obius band.
\end{mainthm}

The mechanism is a forcing argument, illustrated in Figure~\ref{fig:sublevel}. At time $b$ both the degree-one barcode and the degree-zero barcode are visible: every cycle must be complete, so every vertex is present, while $r$ components must survive, so no bridge can be present. The bridges are therefore postponed to the single merger time $d$, and before $d$ the cycles evolve independently. Theorem~\ref{thm:A} is Theorem~\ref{thm:tree} together with Propositions~\ref{prop:circle} and~\ref{prop:mobius}. Taking $\Gamma$ to be a path, all $C_i$ triangles, and attaching consecutive bridges at distinct vertices gives planar graphs of maximum degree at most three with $3r$ vertices and $4r-1$ edges (Corollary~\ref{cor:planar}); for $r=2$ this is the six-vertex graph of Example~\ref{ex:dumbbell}, whose fiber has $H_2\cong\Z$.

\emph{Comparison.} Theorem~\ref{thm:A} disproves the graph conjecture of~\cite{LHP} for every $r\ge2$ and shows that the degrees carrying homology are unbounded on connected graphs, already on planar graphs of maximum degree at most three. The computations of~\cite{LHP} on the six-vertex graph of Example~\ref{ex:dumbbell} did not include the order of endpoints of $D^{(2)}$ (Remark~\ref{rem:LHPcomp}). For the triangle, Leygonie and Tillmann identified the single-cycle fiber $X_{C}(a,b)$ with a M\"obius band~\cite[Appendix~A.2]{LT}; Proposition~\ref{prop:mobius} reproves this combinatorially, and Theorem~\ref{thm:A} shows that products of these fibers occur as complete fibers of connected graphs.

\subsubsection*{2. Lower-star filters}
Vertex signals on graphs are summarized by lower-star filters, which give each edge the larger of the values of its endpoints. Let $T_1,\dots,T_r$ be triangles (three-cycles), let $\Gamma$ be a tree on $[r]$, and, for each edge $\eta$ of $\Gamma$, replace the bridge of the previous construction by a path of length two through a new vertex $w_\eta$. The resulting graph $\Ghat_\Gamma$ has $4r-1$ vertices and $5r-2$ edges (Construction~\ref{con:sub}). Put
\[
Y(a,b)=\bigl\{x\in\R^3:\ \min_i x_i=a,\ \max_i x_i=b\bigr\}.
\]

\begin{mainthm}[Lower-star tori]\label{thm:B}
For $a<b<d$, every filter in the lower-star fiber of $\Ghat_\Gamma$ over $D^{(r)}(a,b,d)$, that is, every lower-star filter with this barcode, gives every new vertex $w_\eta$ the value $d$, and restricting vertex values to the triangles is a homeomorphism from this fiber onto $Y(a,b)^r$. Since $Y(a,b)$ is a hexagon, the lower-star fiber is homeomorphic to the $r$-torus $(S^1)^r$.
\end{mainthm}

This is Theorem~\ref{thm:lowerstar}. The subdivision is needed: on $G_\Gamma$ itself a lower-star bridge enters with its later endpoint, no later than time $b$, and the lower-star fiber over $D^{(r)}$ is empty for $r\ge2$ (Remark~\ref{rem:subdivision}).

\emph{Comparison.} Lower-star fibers consist of contractible components on subdivided intervals~\cite{CMW}, typically have components homotopy equivalent to circles on subdivided circles, and are homotopy equivalent to wedges of circles on star-shaped trees for two-point diagrams~\cite{MW}. The lower-star fibers computed in~\cite{LHP} on small graphs also have homology only in degrees zero and one. Theorem~\ref{thm:B} gives lower-star fibers on connected graphs that are homeomorphic to tori of every dimension. The hexagon $Y(a,b)$ is the lower-star fiber of one triangle, described in~\cite[Appendix~A.4]{LT}.

\subsubsection*{3. Distinct endpoints}
Coincident endpoints are not responsible for the phenomenon. The following explicit barcodes have pairwise distinct finite endpoints; in them all degree-zero births precede all degree-one births, which precede all deaths, and the deaths occur in the order of the corresponding births. Let
\begin{equation}\label{eq:Br}
B^{(r)}_0=\{[1,\infty)\}\sqcup\bigl\{[k,2r+k-1):2\le k\le r\bigr\},\qquad B^{(r)}_1=\bigl\{[r+k,\infty):1\le k\le r\bigr\},
\end{equation}
and $B^{(r)}_q=\varnothing$ for $q\ge2$. Its finite endpoints are $1,2,\dots,3r-1$, each occurring once. For a tree $\Gamma$ on $[r]$ let $c(\Gamma)$ be the number of bijections $\alpha:[r]\to[r]$ such that $\alpha^{-1}(\{1,\dots,k\})$ spans a connected subgraph of $\Gamma$ for every $k$ (Definition~\ref{def:prefix}).

\begin{mainthm}[Distinct endpoints]\label{thm:C}
The fiber $\PH^{-1}_{G_\Gamma}(B^{(r)})$ has exactly $c(\Gamma)\,r!$ connected components. They are indexed by the pairs $(\alpha,\omega)$, where $\alpha$ is one of the bijections counted by $c(\Gamma)$ and $\omega:[r]\to\{r+1,\dots,2r\}$ is any bijection, and the component indexed by $(\alpha,\omega)$ is homeomorphic to $\prod_{i}X_{C_i}(\alpha(i),\omega(i))$, hence homotopy equivalent to $(S^1)^r$. In particular the Betti numbers $\beta_q=\dim_\kk H_q(\,\cdot\,;\kk)$ of the fiber are
\[
\beta_q\bigl(\PH^{-1}_{G_\Gamma}(B^{(r)})\bigr)=c(\Gamma)\,r!\,\binom rq\qquad(0\le q\le r).
\]
If all cycles are triangles, each component is homeomorphic to $M^r$, and the lower-star fiber of $\Ghat_\Gamma$ over $B^{(r)}$ is the disjoint union of $c(\Gamma)\,r!$ copies of $(S^1)^r$. If $\Gamma$ is a path, $c(\Gamma)=2^{r-1}$; if $\Gamma$ is a star and $r\ge2$, $c(\Gamma)=2(r-1)!$. For every tree, $c(\Gamma)$ is given by the hook-length formula of Lemma~\ref{lem:prefix}(iv).
\end{mainthm}

The two choices are independent: $\alpha(i)$ is the degree-zero birth carried by $C_i$, subject to the elder rule, which forces the initial segments of the ordering to be connected, and $\omega(i)$ is the degree-one birth carried by $C_i$. Theorem~\ref{thm:C} is Theorem~\ref{thm:generic} with Lemma~\ref{lem:prefix} and Corollary~\ref{cor:counts}. For $r=2$ the Betti numbers are $(4,8,4)$.

\emph{Comparison.} For functions on the interval, Curry enumerated the fiber over a generic barcode up to graph-equivalence, through chiral merge trees~\cite{Curry}; for continuous functions on a geometric tree with at least one branch point, Beers and Leygonie showed that the path components of the fiber over a generic barcode correspond to merge trees with that barcode, and computed their homotopy types for barcodes with one or two intervals~\cite{BL}. On graphs with cycles, Theorem~\ref{thm:C} shows that genericity of the endpoints does not remove higher homology: the components are counted exactly and every one of them has the homotopy type of an $r$-torus.

\subsection{The special barcode of Conjecture~1}\label{ssec:special}
For a connected complex $K$, Conjecture~1 of~\cite{LHP} concerns the barcode $D^K$ (denoted $D_K$ there) with one interval $[1,\infty)$ in degree zero, $\beta_q(K)$ intervals $[2,\infty)$ in each degree $q\ge1$, and no finite intervals; it predicts that $\PH^{-1}(D^K)$ and $K$ have the same Betti numbers. For this barcode the vanishing above degree one does hold on graphs: if $K$ is a connected graph, then $\PH^{-1}(D^K)\simeq K$ over every field (Proposition~\ref{prop:graphDK}). The single-cycle fibers $X_C(1,2)$ of Theorem~\ref{thm:A} are of this type. On the other hand, the Betti-number statement cannot be strengthened to a homotopy equivalence: for an $\F_2$-acyclic complex that is not contractible, such as a triangulated pseudo-projective plane of order three, the fiber over $D^K$ is contractible (Proposition~\ref{prop:acyclic} and Example~\ref{ex:moore}). A public manuscript of Jin proposes a proof of Conjecture~1 over $\F_2$ for connected complexes~\cite{Jin}; the first step of that argument is used in Proposition~\ref{prop:graphDK}, and nothing in Sections~\ref{sec:cycle}--\ref{sec:generic} depends on it.

\subsection{Relation to previous work}\label{ssec:previous}
The fiber of the persistence map has been studied in several settings, and the results above sit inside this line. Curry enumerated fibers of functions on the interval up to graph-equivalence~\cite{Curry}; Cyranka, Mischaikow and Weibel proved that the connected components of lower-star fibers on subdivided intervals are contractible~\cite{CMW}; Mischaikow and Weibel found circles and wedges of circles for subdivided circles and star-shaped trees~\cite{MW}; Leygonie and Beers described fibers of Morse functions through isotopy orbits~\cite{LB}; and Beers and Leygonie treated continuous functions on geometric trees, where a branch point is needed for their correspondence between path components and merge trees~\cite{BL}. For simplicial complexes, the polyhedral structure of~\cite{LT} and the algorithm of~\cite{LHP} are the general framework. The combinatorial model of single-cycle fibers in Lemma~\ref{lem:twolevel} is an instance of that polyhedral structure: filters with minimum $a$, maximum $b$ and sublevel complexes in a prescribed family form the order complex of that family. The same device appears in Jin's manuscript for the barcode $D^K$~\cite{Jin}. The new ingredient is the bridge-forcing argument, which assembles single-cycle fibers into complete fibers of connected graphs. A search of the literature did not reveal earlier examples of graph fibers with homology above degree one.

\subsection{Organization and conventions}\label{ssec:organization}
Section~\ref{sec:prelim} fixes conventions and proves three lemmas on reading a barcode from sublevel complexes. Section~\ref{sec:cycle} treats one cycle. Sections~\ref{sec:tree}, \ref{sec:lowerstar} and~\ref{sec:generic} prove Theorems~\ref{thm:A}, \ref{thm:B} and~\ref{thm:C}. Section~\ref{sec:special} treats the special barcode $D^K$, and Section~\ref{sec:computations} reports exact computations. The exact finite computations of Section~\ref{sec:computations} serve as independent controls and are not used in any proof. Homology has coefficients in a fixed field $\kk$ unless another ring is indicated. The symbol $\cong$ denotes a homeomorphism of spaces or an isomorphism of modules, $\simeq$ a homotopy equivalence, $\#S$ the number of elements of a finite set $S$, and $|\cdot|$ the geometric realization of a simplicial complex.

\section{Filters, barcodes and fibers}\label{sec:prelim}

The conventions follow~\cite{LHP}. The three lemmas below are standard consequences of the interval decomposition; they are stated in the precise form used later, so that every forcing step in the proofs reduces to one of them.

\subsection{Filters and fibers}\label{ssec:filters}
A finite simplicial complex is identified with its set of nonempty simplices and with its geometric realization when homology is taken. A \emph{graph} is a simplicial complex of dimension at most one; a subgraph is a subcomplex, and the subgraph \emph{induced} by a set $U$ of vertices consists of $U$ and of the edges with both endpoints in $U$. For $n\ge3$, an \emph{$n$-cycle} is a graph isomorphic to the graph with vertices $\Z/n$ and edges $\{i,i+1\}$; a \emph{triangle} is a $3$-cycle, and triangles are never filled.

\begin{definition}\label{def:basic}
Let $K$ be a finite simplicial complex and $I\subset\R$ a compact interval.
\begin{enumerate}
\item A \emph{filter} is a function $f:K\to I$ with $f(\tau)\le f(\sigma)$ whenever $\tau$ is a face of $\sigma$. The set $\Filt_I(K)$ of filters carries the Euclidean topology of $\R^K$.
\item For $t\in\R$ the \emph{sublevel complexes} are $K^f_t=\{\sigma:f(\sigma)\le t\}$ and $K^f_{<t}=\{\sigma:f(\sigma)<t\}$; both are subcomplexes. The superscript $f$ is dropped when no confusion arises.
\item For $q\ge0$ the \emph{persistence module} $V_q(f)$ assigns $H_q(K^f_t;\kk)$ to $t\in\R$, with the maps induced by the inclusions $K^f_s\subseteq K^f_t$, $s\le t$.
\item Since $f$ takes finitely many values, $V_q(f)$ is finite-dimensional at every $t$ and constant, with identity structure maps, on each interval between consecutive values of $f$ that is closed on the left and open on the right. Hence it is a direct sum of finitely many interval modules $\kk_{[\lambda,\mu)}$ with $-\infty<\lambda<\mu\le\infty$, where $\lambda$ is a value of $f$ and $\mu$ is a value of $f$ or $\infty$, uniquely up to order~\cite{CB}; the interval module $\kk_{[\lambda,\mu)}$ is $\kk$ on $[\lambda,\mu)$ with identity maps and zero elsewhere. The multiset of these intervals is $\PH_q(f)$, and $\PH(f)=(\PH_q(f))_{q\ge0}$ is the \emph{barcode} of $f$. Intervals with $\mu=\infty$ are \emph{essential}; the others are \emph{finite}.
\item A \emph{barcode} is a sequence $D=(D_q)_{q\ge0}$ of finite multisets of intervals $[\lambda,\mu)$, $\lambda<\mu\le\infty$, almost all empty. Its \emph{fiber} is $\PH_K^{-1}(D)=\{f\in\Filt_I(K):\PH(f)=D\}$ with the subspace topology; it depends on the fixed choices of $I$ and $\kk$, which are suppressed from the notation.
\item A filter is \emph{lower-star} if $f(\sigma)=\max_{v\in\sigma}f(v)$ for every simplex $\sigma$. The set of lower-star filters is denoted $\Low_I(K)$, and $\Low_I(K)\cap\PH_K^{-1}(D)$ is the \emph{lower-star fiber}. For $x\in I^{\mathrm{Vert}(K)}$, where $\mathrm{Vert}(K)$ is the vertex set, let $f_x$ be the lower-star filter with $f_x(v)=x_v$. Restriction to vertices is a homeomorphism $\Low_I(K)\to I^{\mathrm{Vert}(K)}$, since its inverse $x\mapsto f_x$ is continuous.
\end{enumerate}
\end{definition}

\begin{remark}\label{rem:conventions}
The definitions agree with those of~\cite{LHP}. There, barcodes are normalized so that the distinct finite endpoints are $1,2,\dots,n_D$, where $n_D$ is their number, and filters take values in $[1,n_D+1]$; intervals are written as pairs $(\lambda,\mu)$, and intervals of length zero do not occur because the modules are indexed by real numbers. In Sections~\ref{sec:cycle}--\ref{sec:generic}, every filter in the fibers under consideration takes values between the smallest and the largest finite endpoint of the barcode; this is part of each proof. These fibers therefore do not depend on $I$, provided $I$ contains all finite endpoints, and with normalized endpoints they are exactly the fibers of~\cite{LHP}. The barcodes $D^{(r)}(1,2,3)$ and $B^{(r)}$ are normalized. The experiments of~\cite{LHP} use $\kk=\F_2$; all results below hold over every field.
\end{remark}

\subsection{Reading a barcode}\label{ssec:reading}
The proofs determine barcodes and constrain filters through the following counting statements. For a filter $f$ and $s\in\R$, choose $\varepsilon>0$ smaller than the distance from $s$ to every value of $f$ different from $s$; then $K_{<s}=K_{s-\varepsilon}$, and the map $H_q(K_{<s})\to H_q(K_s)$ is the structure map of $V_q(f)$ from $s-\varepsilon$ to $s$.

\begin{lemma}[Reading a barcode]\label{lem:read}
Let $f\in\Filt_I(K)$, $q\ge0$ and $s\le t$.
\begin{enumerate}
\item $\dim H_q(K_t)=\#\{[\lambda,\mu)\in\PH_q(f):\lambda\le t<\mu\}$.
\item $\rk\bigl(H_q(K_s)\to H_q(K_t)\bigr)=\#\{[\lambda,\mu)\in\PH_q(f):\lambda\le s,\ t<\mu\}$ and $\rk\bigl(H_q(K_{<s})\to H_q(K_t)\bigr)=\#\{[\lambda,\mu)\in\PH_q(f):\lambda<s,\ t<\mu\}$.
\item The number of intervals of $\PH_q(f)$ with left endpoint $s$ equals $\dim\coker\bigl(H_q(K_{<s})\to H_q(K_s)\bigr)$, and the number with right endpoint $s$ equals $\dim\ker\bigl(H_q(K_{<s})\to H_q(K_s)\bigr)$.
\end{enumerate}
\end{lemma}

\begin{proof}
Each statement is additive over direct sums, so it suffices to check it for one interval module $\kk_{[\lambda,\mu)}$. For~(i) and the first part of~(ii) this is immediate: the map from $s$ to $t$ has rank one exactly when $[s,t]\subseteq[\lambda,\mu)$. The second part of~(ii) is the first applied to $s-\varepsilon$, since $\lambda\le s-\varepsilon$ if and only if $\lambda<s$ for $\varepsilon$ as above. For~(iii), the map from $s-\varepsilon$ to $s$ of $\kk_{[\lambda,\mu)}$ is an isomorphism if $\lambda<s<\mu$, is $0\to\kk$ if $\lambda=s$, is $\kk\to0$ if $\mu=s$, and is $0\to0$ otherwise; its cokernel and kernel have dimension one exactly in the second and third cases.
\end{proof}

In degree zero, $H_0(K_s)\to H_0(K_t)$ sends the class of a component of $K_s$ to the class of the component of $K_t$ containing it, so its rank is the number of components of $K_t$ that meet $K_s$. This turns Lemma~\ref{lem:read}(ii) into the elder rule~\cite[Chapter~VII]{EH}, in the form needed below.

\begin{lemma}[Elder rule]\label{lem:elder}
Let $f\in\Filt_I(K)$ and $s\in\R$, and suppose that $\PH_0(f)$ contains exactly one interval with left endpoint $s$, say $[s,\mu)$. Then
\[
\mu=\min\bigl\{t\ge s:\ \text{every component of }K_t\text{ that meets }K_s\text{ also meets }K_{<s}\bigr\},
\]
with $\min\varnothing=\infty$.
\end{lemma}

\begin{proof}
For $t\ge s$, subtract the two formulas of Lemma~\ref{lem:read}(ii) in degree zero: the difference $\rk(H_0(K_s)\to H_0(K_t))-\rk(H_0(K_{<s})\to H_0(K_t))$ counts the intervals with left endpoint $s$ and right endpoint greater than $t$, so it equals $1$ if $t<\mu$ and $0$ if $t\ge\mu$. By the description of the maps in degree zero, the same difference is the number of components of $K_t$ that meet $K_s$ but not $K_{<s}$. Hence the set of $t\ge s$ at which every component meeting $K_s$ meets $K_{<s}$ is exactly $[\mu,\infty)$, empty if $\mu=\infty$.
\end{proof}

\subsection{Disjoint pieces}\label{ssec:disjoint}
Before the first bridge enters, the filtered graphs of Sections~\ref{sec:tree}--\ref{sec:generic} are disjoint unions of filtered cycles. The next lemma transfers births and deaths between the whole complex and the pieces at those times.

\begin{lemma}[Disjoint pieces]\label{lem:pieces}
Let $L^1,\dots,L^r$ be pairwise disjoint subcomplexes of $K$, let $f\in\Filt_I(K)$, write $f_i=f|_{L^i}$, and let $t_*\in\R$ satisfy $K^f_{<t_*}\subseteq L^1\cup\dots\cup L^r$. Then for every $s<t_*$ and every $q\ge0$, the number of intervals of $\PH_q(f)$ with left endpoint $s$ equals the sum over $i$ of the numbers of intervals of $\PH_q(f_i)$ with left endpoint $s$, and the same holds for right endpoints.
\end{lemma}

\begin{proof}
Each $f_i$ is a filter on the subcomplex $L^i$. For $t<t_*$ one has $K^f_t\subseteq K^f_{<t_*}$, so $K^f_t$ is the disjoint union of the subcomplexes $K^f_t\cap L^i=(L^i)^{f_i}_t$. Homology of a disjoint union is the direct sum of the homologies of its parts, compatibly with inclusions. Hence for $s<t_*$ the map $H_q(K_{<s})\to H_q(K_s)$ is the direct sum of the corresponding maps for the $f_i$, and the dimensions of kernels and cokernels add. Lemma~\ref{lem:read}(iii) converts them into counts of endpoints.
\end{proof}

\section{The fiber of one cycle}\label{sec:cycle}

The building blocks of all fibers below are the fibers of a single cycle over the barcode with one essential interval in each of the degrees zero and one. They are identified with order complexes (Lemmas~\ref{lem:twolevel} and~\ref{lem:cyclechar}); then their homotopy type is determined (Proposition~\ref{prop:circle}), the fiber of a triangle is shown to be a M\"obius band (Proposition~\ref{prop:mobius}), and the lower-star fiber of a triangle is described (Lemma~\ref{lem:hexagon}).

For real numbers $a<b$, let $D(a,b)$ be the barcode with $D(a,b)_0=\{[a,\infty)\}$, $D(a,b)_1=\{[b,\infty)\}$ and no other intervals. For a cycle $C$ put
\[
X_C(a,b)=\PH_C^{-1}(D(a,b))\subseteq\Filt_I(C),\qquad a,b\in I.
\]

\subsection{Two-level filters and order complexes}\label{ssec:twolevel}
Filters with prescribed minimum and maximum values whose intermediate sublevel complexes belong to a fixed family admit an order-complex description. This is the source of all the combinatorial models used later. For a general complex, a barcode with two finite endpoints does not by itself force all filter values between them; for cycles this is proved in Lemma~\ref{lem:cyclechar}, and for the barcode $D^K$ it is arranged by the truncation in Proposition~\ref{prop:graphDK}.

For a finite poset $\mathcal P$, the order complex $\Delta(\mathcal P)$ is the simplicial complex whose simplices are the nonempty chains of $\mathcal P$. A point of its realization $|\Delta(\mathcal P)|$ is a formal convex combination $\sum_{p}\theta_p\,p$ with $\theta_p\ge0$, $\sum_p\theta_p=1$, whose support $\{p:\theta_p>0\}$ is a chain. The topology is the Euclidean topology on each closed simplex, and a map out of $|\Delta(\mathcal P)|$ is continuous if and only if its restriction to every closed simplex is continuous.

\begin{lemma}[Two-level filters]\label{lem:twolevel}
Let $K$ be a finite simplicial complex, let $a<b$ lie in $I$, and let $\cS$ be a set of nonempty proper subcomplexes of $K$, partially ordered by inclusion. Put
\[
X_\cS(a,b)=\bigl\{f\in\Filt_I(K):\ \min f=a,\ \max f=b,\ K^f_t\in\cS\text{ for all }t\in[a,b)\bigr\}.
\]
For $A\in\cS$ let $f_A(\sigma)=a$ if $\sigma\in A$ and $f_A(\sigma)=b$ otherwise. Then
\[
\Phi:|\Delta(\cS)|\longrightarrow X_\cS(a,b),\qquad \Phi\Bigl(\sum_A\theta_A\,A\Bigr)=\sum_A\theta_A\,f_A,
\]
is a well-defined homeomorphism.
\end{lemma}

\begin{proof}
Each $f_A$ is a filter, because $A$ is a subcomplex: if $\tau$ is a face of $\sigma\in A$, then $\tau\in A$. Convex combinations of filters are filters, so $\Phi$ takes values in $\Filt_I(K)$. It is affine on each closed simplex and compatible with passage to faces, since a vertex with $\theta_A=0$ contributes nothing; hence $\Phi$ is continuous.

Let $\xi=\sum_{i=1}^k\theta_iA_i$ with $A_1\subsetneq\dots\subsetneq A_k$ and all $\theta_i>0$. For a simplex $\sigma$ let $j(\sigma)=\min\{i:\sigma\in A_i\}$, with $j(\sigma)=k+1$ if $\sigma\notin A_k$, and put $\Theta_j=\sum_{i\ge j}\theta_i$, so that $\Theta_{k+1}=0$. Since $\sigma\in A_i$ exactly when $i\ge j(\sigma)$,
\begin{equation}\label{eq:twolevelformula}
\Phi(\xi)(\sigma)=b-(b-a)\,\Theta_{j(\sigma)}.
\end{equation}
The numbers $t_j=b-(b-a)\Theta_j$ satisfy $a=t_1<t_2<\dots<t_k<t_{k+1}=b$. The value $t_j$ is taken on $A_j\setminus A_{j-1}$ (with $A_0=\varnothing$) and $b$ is taken off $A_k$; all these sets are nonempty because the chain is strict, $A_1\ne\varnothing$ and $A_k\ne K$. Hence $\min\Phi(\xi)=a$, $\max\Phi(\xi)=b$, and the sublevel complex at $t\in[t_j,t_{j+1})$ is $A_j$. Therefore $\Phi(\xi)\in X_\cS(a,b)$, and $\xi$ can be read off from $\Phi(\xi)$: the chain consists of its sublevel complexes at its values below $b$, and $\theta_j=(t_{j+1}-t_j)/(b-a)$. So $\Phi$ is injective.

For surjectivity, let $f\in X_\cS(a,b)$ have distinct values $a=t_1<\dots<t_k<t_{k+1}=b$, where $k\ge1$. Put $A_j=K^f_{t_j}$ for $1\le j\le k$; these lie in $\cS$, and $A_j\subsetneq A_{j+1}$ for $j<k$ because a simplex with value $t_{j+1}$ lies in $A_{j+1}\setminus A_j$. With $\theta_j=(t_{j+1}-t_j)/(b-a)>0$, which sum to one, formula~\eqref{eq:twolevelformula} shows that $\Phi(\sum_j\theta_jA_j)$ takes the value $t_j$ on $A_j\setminus A_{j-1}$ and $b$ off $A_k$, as $f$ does. Finally, $|\Delta(\cS)|$ is compact and $X_\cS(a,b)\subseteq\R^K$ is Hausdorff, so the continuous bijection $\Phi$ is a homeomorphism.
\end{proof}

\subsection{One cycle}\label{ssec:onecycle}
For a cycle the admissible sublevel complexes are exactly the nonempty, proper, connected subcomplexes. Let $C$ be an $n$-cycle, $n\ge3$, and let $P(C)$ be the set of nonempty proper connected subcomplexes of $C$, ordered by inclusion; its elements are the single vertices and the arcs, that is, paths of $1,\dots,n-1$ consecutive edges together with their vertices.

\begin{lemma}[Cycle fibers]\label{lem:cyclechar}
$X_C(a,b)=X_{P(C)}(a,b)$. In particular, every filter in $X_C(a,b)$ takes values in $[a,b]$, and $X_C(a,b)\cong|\Delta(P(C))|$.
\end{lemma}

\begin{proof}
A subcomplex of $C$ has nonzero first homology if and only if it is all of $C$: a proper subcomplex misses some edge $\sigma_0$, so it is a subgraph of the path obtained from $C$ by deleting $\sigma_0$, and has no cycles.

Let $f\in X_C(a,b)$. By Lemma~\ref{lem:read}(i) in degree zero, $C_t$ is empty for $t<a$ and connected and nonempty for $t\ge a$; since $f$ takes finitely many values, $\min f=a$. In degree one, $H_1(C_t)=0$ for $t<b$ and $H_1(C_t)\ne0$ for $t\ge b$, so $C_t\ne C$ for $t<b$ and $C_b=C$, that is, $\max f=b$. Thus $C_t\in P(C)$ for $t\in[a,b)$.

Conversely, let $f\in X_{P(C)}(a,b)$. Then $C_t$ is empty for $t<a$, connected and nonempty for $t\ge a$ (it equals $C$ for $t\ge b$), and an inclusion of nonempty connected complexes induces an isomorphism on $H_0$; so $V_0(f)\cong\kk_{[a,\infty)}$. Also $H_1(C_t)=0$ for $t<b$, while $C_t=C$ for $t\ge b$ with identity maps; so $V_1(f)\cong\kk_{[b,\infty)}$. Higher homology vanishes. Hence $\PH(f)=D(a,b)$. The last assertion is Lemma~\ref{lem:twolevel}.
\end{proof}

The homotopy type follows from Quillen's fiber lemma~\cite[Proposition~1.6]{Quillen}: if $\iota:\mathcal P\to\mathcal Q$ is an order-preserving map of finite posets such that $|\Delta(\iota^{-1}(\mathcal Q_{\le z}))|$ is contractible for every $z\in\mathcal Q$, where $\mathcal Q_{\le z}=\{z'\in\mathcal Q:z'\le z\}$, then the induced map $|\Delta(\mathcal P)|\to|\Delta(\mathcal Q)|$ is a homotopy equivalence. For a simplicial complex $L$, let $\cF(L)$ be its face poset; then $\Delta(\cF(L))$ is the barycentric subdivision $\sd L$, and $|\sd L|\cong|L|$.

\begin{proposition}[Homotopy type]\label{prop:circle}
For every cycle $C$ and $a<b$, $X_C(a,b)\simeq S^1$.
\end{proposition}

\begin{proof}
Send a simplex $\sigma$ of $C$ to its closure $\bar\sigma$, the subcomplex formed by $\sigma$ and its faces; this is a vertex or a single edge with its endpoints, so it lies in $P(C)$, and $\iota:\cF(C)\to P(C)$, $\sigma\mapsto\bar\sigma$, preserves order. For $A\in P(C)$, $\iota^{-1}(P(C)_{\le A})=\{\sigma:\sigma\in A\}=\cF(A)$, whose order complex is $\sd A$. Since $A$ is a vertex or an arc, $|\sd A|$ is contractible. By Quillen's fiber lemma, $|\Delta(P(C))|\simeq|\sd C|\cong S^1$, and Lemma~\ref{lem:cyclechar} identifies $|\Delta(P(C))|$ with $X_C(a,b)$.
\end{proof}

\subsection{The triangle}\label{ssec:triangle}
For a triangle the order complex is small enough to identify up to homeomorphism. The closed M\"obius band is $M=[0,1]\times[0,1]/{\sim}$, where $(0,y)\sim(1,1-y)$ for $y\in[0,1]$. Let $T$ have vertices $v_0,v_1,v_2$. The poset $P(T)$ has nine elements: the three vertices $\langle v_i\rangle$, the three closed edges $\langle v_iv_j\rangle$, and the three two-edge paths $\pi_k=\langle v_kv_i\rangle\cup\langle v_kv_j\rangle$ through $v_k$, where $\{i,j,k\}=\{0,1,2\}$. The relations are $\langle v_i\rangle<\langle v_iv_j\rangle$, $\langle v_i\rangle<\pi_k$ for all $i,k$, and $\langle v_iv_j\rangle<\pi_k$ if and only if $k\in\{i,j\}$.

\begin{proposition}[M\"obius band]\label{prop:mobius}
$|\Delta(P(T))|$ is homeomorphic to the closed M\"obius band $M$. Consequently $X_T(a,b)\cong M$ for all $a<b$.
\end{proposition}

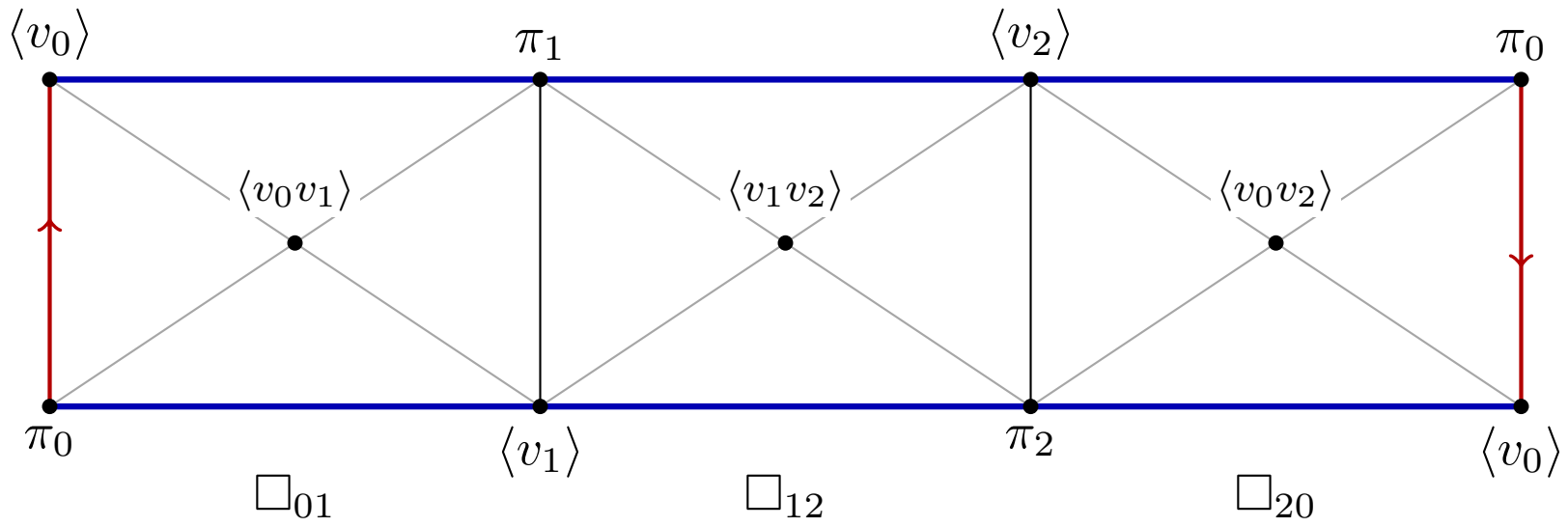
\begin{figure}[t]
\centering
\begin{tikzpicture}[x=1.12cm,y=1.12cm,lab/.style={font=\small},clab/.style={font=\scriptsize,fill=white,inner sep=1pt}]
\coordinate (A0) at (0,2); \coordinate (B0) at (0,0);
\coordinate (A1) at (3,2); \coordinate (B1) at (3,0);
\coordinate (A2) at (6,2); \coordinate (B2) at (6,0);
\coordinate (A3) at (9,2); \coordinate (B3) at (9,0);
\coordinate (C1) at (1.5,1); \coordinate (C2) at (4.5,1); \coordinate (C3) at (7.5,1);
\foreach \c/\a/\b/\aa/\bb in {C1/A0/B0/A1/B1,C2/A1/B1/A2/B2,C3/A2/B2/A3/B3}{\draw[gray!70] (\c)--(\a) (\c)--(\b) (\c)--(\aa) (\c)--(\bb);}
\draw (A1)--(B1) (A2)--(B2);
\draw[very thick,blue!70!black] (A0)--(A1)--(A2)--(A3) (B0)--(B1)--(B2)--(B3);
\draw[thick,red!70!black,->] (B0)--(0,1.15); \draw[thick,red!70!black] (0,1.1)--(A0);
\draw[thick,red!70!black,->] (A3)--(9,0.85); \draw[thick,red!70!black] (9,0.9)--(B3);
\foreach \pt in {A0,B0,A1,B1,A2,B2,A3,B3,C1,C2,C3}{\fill (\pt) circle (1.5pt);}
\node[lab,above] at (A0) {$\langle v_0\rangle$}; \node[lab,below] at (B0) {$\pi_0$};
\node[lab,above] at (A1) {$\pi_1$}; \node[lab,below] at (B1) {$\langle v_1\rangle$};
\node[lab,above] at (A2) {$\langle v_2\rangle$}; \node[lab,below] at (B2) {$\pi_2$};
\node[lab,above] at (A3) {$\pi_0$}; \node[lab,below] at (B3) {$\langle v_0\rangle$};
\node[clab] at (1.5,1.32) {$\langle v_0v_1\rangle$}; \node[clab] at (4.5,1.32) {$\langle v_1v_2\rangle$}; \node[clab] at (7.5,1.32) {$\langle v_0v_2\rangle$};
\node[lab] at (1.5,-0.55) {$\square_{01}$}; \node[lab] at (4.5,-0.55) {$\square_{12}$}; \node[lab] at (7.5,-0.55) {$\square_{20}$};
\end{tikzpicture}
\caption{The order complex $\Delta_T=\Delta(P(T))$ of Proposition~\ref{prop:mobius}. Each square $\square_{ij}$ consists of the four triangles containing the closed edge $\langle v_iv_j\rangle$. The two vertical ends are the same edge $\langle v_0\rangle\pi_0$ and are glued in the directions of the arrows, with a half twist, so $|\Delta_T|$ is a M\"obius band. The thick horizontal edges form its boundary hexagon. By Lemma~\ref{lem:twolevel}, a point of the triangle $\langle v_i\rangle<\langle v_iv_j\rangle<\pi_k$ is a filter of $T$ that takes the value $a$ on $v_i$, an intermediate value on the remaining simplices of the edge $v_iv_j$, a later value on the remaining simplices of $\pi_k$, and $b$ on the last edge.}
\label{fig:mobius}
\end{figure}

\begin{proof}
Write $\Delta_T=\Delta(P(T))$. Its vertices are the nine elements of $P(T)$. Its edges are the $6+9+6=21$ comparable pairs, and its triangles are the $12$ chains $\langle v\rangle<\langle v_iv_j\rangle<\pi_k$ with $v\in\{v_i,v_j\}$ and $k\in\{i,j\}$; every triangle contains exactly one closed edge $\langle v_iv_j\rangle$.

Group the triangles by that closed edge. The four triangles containing $\langle v_iv_j\rangle$ are the chains through $\langle v_i\rangle$ or $\langle v_j\rangle$ and through $\pi_i$ or $\pi_j$; they form a square $\square_{ij}$ with center $\langle v_iv_j\rangle$ and boundary $\langle v_i\rangle\,\pi_i\,\langle v_j\rangle\,\pi_j$, each triangle being the cone from the center over one side. Two squares $\square_{ij}$ and $\square_{jk}$ share exactly the side $\langle v_j\rangle\pi_j$, since $\langle v_j\rangle$ and $\pi_j$ are the only common corners and $\langle v_j\rangle<\pi_j$. Place $\square_{01}$, $\square_{12}$, $\square_{20}$ side by side as in Figure~\ref{fig:mobius}: the side shared by consecutive squares is the vertical segment between them, the left side of $\square_{01}$ runs from $\pi_0$ at the bottom to $\langle v_0\rangle$ at the top, and the right side of $\square_{20}$ runs from $\pi_0$ at the top to $\langle v_0\rangle$ at the bottom. Every simplex of $\Delta_T$ occurs exactly once in this rectangle, except the edge $\langle v_0\rangle\pi_0$ and its two vertices, which occur on both vertical ends with opposite orientations. Map the rectangle onto $|\Delta_T|$ affinely on each of its twelve triangles, using the triangulation of Figure~\ref{fig:mobius}; adjacent triangles agree on common edges, so the map is continuous. It identifies exactly the two vertical ends, by the reversal, and is otherwise injective. Hence it induces a continuous bijection from the quotient of the rectangle by the reversal of its ends, which is $M$ after rescaling to $[0,1]^2$, onto $|\Delta_T|$; since $M$ is compact and $|\Delta_T|$ is Hausdorff, it is a homeomorphism.

The horizontal sides of the rectangle consist of the six edges $\langle v_i\rangle\pi_k$ with $k\ne i$, each lying in exactly one triangle, so the boundary circle of $M$ is the hexagon
\[
\langle v_0\rangle\,\pi_1\,\langle v_2\rangle\,\pi_0\,\langle v_1\rangle\,\pi_2\,\langle v_0\rangle .
\]
As a consistency check, $|\Delta_T|$ is connected, has Euler characteristic $9-21+12=0$ and one boundary circle, which by the classification of compact surfaces~\cite{GX} characterizes the M\"obius band. The second assertion follows from Lemma~\ref{lem:cyclechar}.
\end{proof}

A M\"obius band deformation retracts onto a circle, so for triangles Proposition~\ref{prop:mobius} gives Proposition~\ref{prop:circle} without Quillen's lemma. Leygonie and Tillmann obtained the M\"obius band by gluing the twelve $2$-dimensional polyhedra of the fiber over their stratum $\mathcal B^1_4$~\cite[Appendix~A.2]{LT}. The twelve triangles of $\Delta_T$ correspond to those polyhedra; the proof above is independent of that computation.

\subsection{Lower-star filters on a triangle}\label{ssec:hexagon}
For lower-star filters the sublevel complexes are induced subgraphs, and every induced subgraph of a triangle is connected. The single-triangle fiber therefore reduces to the extreme values.

\begin{figure}[t]
\centering
\begin{tikzpicture}[x=1.75cm,y=1.75cm,lab/.style={font=\scriptsize}]
\coordinate (O) at (0,0); \coordinate (U) at (0.35,0);
\coordinate (E1) at (-0.95,-0.55); \coordinate (E2) at (0.95,-0.45); \coordinate (E3) at (0.35,1.0);
\coordinate (E12) at (0,-1.0); \coordinate (E13) at (-0.6,0.45); \coordinate (E23) at (1.3,0.55);
\draw[gray!60,dashed] (O)--(E1) (O)--(E2) (O)--(E3) (U)--(E12) (U)--(E13) (U)--(E23);
\draw[very thick,blue!70!black] (E3)--(E23)--(E2)--(E12)--(E1)--(E13)--cycle;
\foreach \pt in {E1,E2,E3,E12,E13,E23}{\fill (\pt) circle (1.6pt);}
\fill[gray] (O) circle (1.3pt); \fill[gray] (U) circle (1.3pt);
\node[lab,above] at (E3) {$(a,a,b)$}; \node[lab,right] at (E23) {$(a,b,b)$};
\node[lab,right] at (E2) {$(a,b,a)$}; \node[lab,below] at (E12) {$(b,b,a)$};
\node[lab,left] at (E1) {$(b,a,a)$}; \node[lab,left] at (E13) {$(b,a,b)$};
\node[lab,gray,left] at (-0.02,0.1) {$(a,a,a)$}; \node[lab,gray,right] at (0.37,0.1) {$(b,b,b)$};
\node[lab] at (0.88,0.9) {$Y_{13}$}; \node[lab] at (1.28,0.02) {$Y_{12}$}; \node[lab] at (0.62,-0.86) {$Y_{32}$};
\node[lab] at (-0.6,-0.92) {$Y_{31}$}; \node[lab] at (-0.98,-0.05) {$Y_{21}$}; \node[lab] at (-0.25,0.86) {$Y_{23}$};
\end{tikzpicture}
\caption{The hexagon $Y(a,b)$ of Lemma~\ref{lem:hexagon} (thick), seen nearly along the diagonal of the cube $[a,b]^3$ of vertex values of a triangle. On the segment $Y_{ij}$ the coordinate $x_i$ equals $a$, $x_j$ equals $b$, and the third coordinate varies. The dashed cube edges at $(a,a,a)$ and $(b,b,b)$ do not belong to $Y(a,b)$, because along them the maximum or the minimum changes.}
\label{fig:hexagon}
\end{figure}
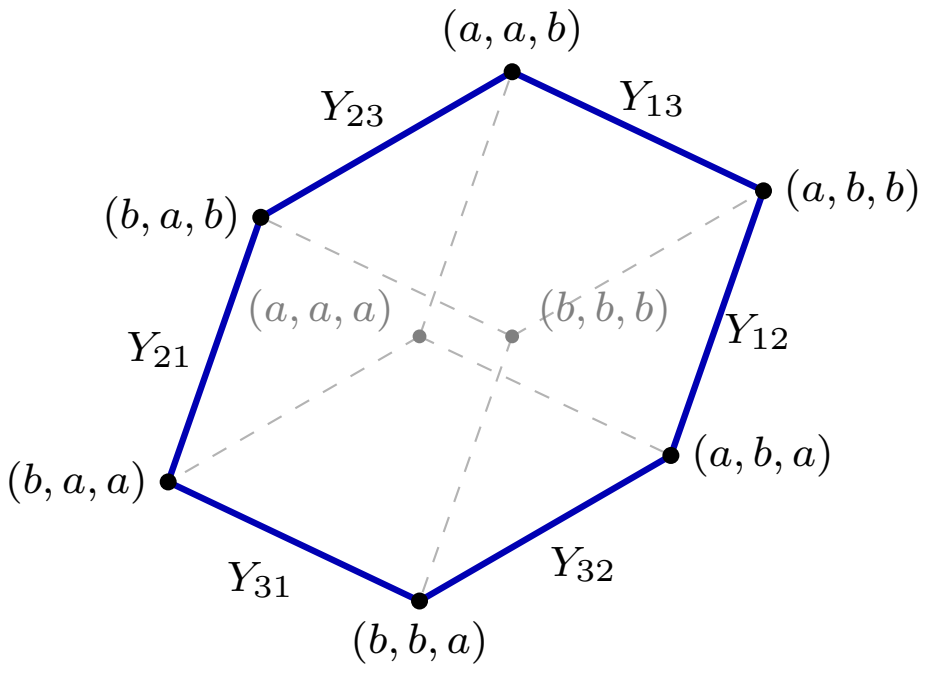

\begin{lemma}[Lower-star triangle]\label{lem:hexagon}
Under restriction to vertices, $\Low_I(T)\cap X_T(a,b)$ is homeomorphic to
\[
Y(a,b)=\{x\in\R^3:\ \min_ix_i=a,\ \max_ix_i=b\},
\]
and $Y(a,b)$ is a hexagon, that is, a simple closed polygon with six edges (Figure~\ref{fig:hexagon}); in particular $Y(a,b)\cong S^1$.
\end{lemma}

\begin{proof}
For a lower-star filter $f_x$ with vertex values $x$, the sublevel complex at $t$ is the subgraph induced by $\{v:x_v\le t\}$. Every induced subgraph of $T$ is empty, a vertex, an edge with its endpoints, or $T$, hence connected when nonempty, and it equals $T$ exactly when $\max_ix_i\le t$. Also $\min f_x=\min_ix_i$ and $\max f_x=\max_ix_i$. By Lemma~\ref{lem:cyclechar}, $f_x\in X_T(a,b)$ if and only if $\min_ix_i=a$, $\max_ix_i=b$ and the sublevel complexes at $t\in[a,b)$ are nonempty, proper and connected; the last condition is automatic once the first two hold. Hence $f_x\in X_T(a,b)$ if and only if $\min_ix_i=a$ and $\max_ix_i=b$. Restriction to vertices is a homeomorphism onto its image (Definition~\ref{def:basic}(vi)).

For an ordered pair $(i,j)$ of distinct indices let $Y_{ij}=\{x:x_i=a,\ x_j=b,\ x_k\in[a,b]\}$, where $k$ is the third index. Then $Y(a,b)=\bigcup_{(i,j)}Y_{ij}$, a union of six segments. A point in the relative interior of $Y_{ij}$ has exactly one coordinate equal to $a$, namely $x_i$, and exactly one equal to $b$, namely $x_j$; so relative interiors of different segments are disjoint. The endpoints are the six points of $\{a,b\}^3$ other than $(a,a,a)$ and $(b,b,b)$, and each lies on exactly two segments; for instance $(a,a,b)$ lies on $Y_{13}$ and $Y_{23}$. Following the segments gives the closed polygon
\[
(a,a,b)\to(a,b,b)\to(a,b,a)\to(b,b,a)\to(b,a,a)\to(b,a,b)\to(a,a,b),
\]
which uses all six segments. Hence $Y(a,b)$ is a hexagon. Each segment is an edge of the cube $[a,b]^3$, and the hexagon is the cycle of cube edges that avoids the two vertices $(a,a,a)$ and $(b,b,b)$.
\end{proof}

The hexagon is the lower-star fiber of the triangle described in~\cite[Appendix~A.4]{LT}, where it is embedded in the M\"obius band.

\section{Trees of cycles: Theorem~\ref{thm:A}}\label{sec:tree}

The proof of Theorem~\ref{thm:A} rests on two lemmas that count cycles and components of subgraphs of a tree of cycles. With them, the barcode $D^{(r)}$ pins down every bridge, and the restriction to the cycles becomes a product decomposition of the whole fiber.

\subsection{Trees of cycles and their subgraphs}\label{ssec:construction}
The graphs are built from disjoint cycles connected along a tree. The counting lemmas are stated for any graph whose cycle space is spanned by disjoint cycles, so that they also apply to the subdivided graphs of Section~\ref{sec:lowerstar}.

\begin{construction}\label{con:tree}
Let $r\ge1$, let $C_1,\dots,C_r$ be pairwise vertex-disjoint cycles, and let $\Gamma$ be a tree with vertex set $[r]$ and edge set $E(\Gamma)$. For each $\eta=\{i,j\}\in E(\Gamma)$ choose a vertex of $C_i$ and a vertex of $C_j$, and join them by a new edge $e_\eta$, the \emph{bridge} of $\eta$. The resulting graph is $G_\Gamma$. Its vertices are those of the cycles, and its edges are the cycle edges and the $r-1$ bridges. It is connected, and its first Betti number, the number of edges minus the number of vertices plus one, equals $r$. Distinct bridges may share endpoints. The attachment vertices are part of the data of $G_\Gamma$ and are suppressed from the notation; none of the results depends on them.
\end{construction}

\begin{lemma}[Cycles of subgraphs]\label{lem:cycles}
Let $G$ be a finite graph containing pairwise vertex-disjoint cycles $C_1,\dots,C_r$, and suppose that $\dim H_1(G)=r$. For every subgraph $L\subseteq G$,
\[
\dim H_1(L)=\#\{i:\ C_i\subseteq L\},
\]
and every inclusion of subgraphs $L\subseteq L'$ induces an injection $H_1(L)\to H_1(L')$.
\end{lemma}

\begin{proof}
A graph has no $2$-simplices, so $H_1(L)$ is the space $Z_1(L)$ of $1$-cycles of $L$, a subspace of $Z_1(L')$ for $L\subseteq L'$; this gives injectivity. Let $\zeta_i\in Z_1(G)$ be the sum of the edges of $C_i$, oriented cyclically; it is a $1$-cycle whose support is the edge set of $C_i$. The supports are pairwise disjoint, so $\zeta_1,\dots,\zeta_r$ are linearly independent and, since $\dim Z_1(G)=r$, form a basis. If $\zeta=\sum_i\delta_i\zeta_i\in Z_1(L)$, then every $i$ with $\delta_i\ne0$ has all edges of $C_i$, and therefore $C_i$ itself, contained in $L$. Hence $Z_1(L)$ is spanned by the $\zeta_i$ with $C_i\subseteq L$.
\end{proof}

\begin{lemma}[Components]\label{lem:components}
Let $L\subseteq G_\Gamma$ be a subgraph that contains every cycle $C_i$. Then $L$ has exactly $r-\#\{\eta:e_\eta\in L\}$ connected components.
\end{lemma}

\begin{proof}
Let $\Gamma_L$ be the subgraph of $\Gamma$ with vertex set $[r]$ and edge set $\{\eta:e_\eta\in L\}$. Every vertex of $L$ lies on some $C_i$, each $C_i$ is connected, and every edge of $L$ outside the cycles is a bridge $e_\eta$ joining $C_i$ to $C_j$ for $\eta=\{i,j\}$. Hence $C_i$ and $C_j$ lie in the same component of $L$ if and only if $i$ and $j$ lie in the same component of $\Gamma_L$: a path in $L$ from $C_i$ to $C_j$ crosses bridges whose tree edges form a walk from $i$ to $j$ in $\Gamma_L$, and conversely a path in $\Gamma_L$ lifts to a path in $L$ because each $C_i$ is connected. Since every component of $L$ contains some $C_i$, the components of $L$ correspond bijectively to those of $\Gamma_L$. The forest $\Gamma_L$ has $r$ vertices and $\#\{\eta:e_\eta\in L\}$ edges, hence that many fewer components than vertices.
\end{proof}

\subsection{The theorem}\label{ssec:treethm}
The detailed form of Theorem~\ref{thm:A} records the forced bridge values and the explicit inverse of the restriction map. The barcode is $D^{(r)}=D^{(r)}(a,b,d)$ from~\eqref{eq:Dr}; for $r=1$ it equals $D(a,b)$ and $d$ plays no role.

\begin{theorem}[Trees of cycles]\label{thm:tree}
Let $G_\Gamma$ be as in Construction~\ref{con:tree}, let $a<b<d$, and let $I$ contain $a$ and $d$. Then:
\begin{enumerate}
\item every $f\in\PH_{G_\Gamma}^{-1}(D^{(r)})$ satisfies $f(e_\eta)=d$ for every $\eta\in E(\Gamma)$ and $f|_{C_i}\in X_{C_i}(a,b)$ for every $i$;
\item the map $\rho(f)=(f|_{C_1},\dots,f|_{C_r})$ is a homeomorphism $\PH_{G_\Gamma}^{-1}(D^{(r)})\to\prod_{i=1}^rX_{C_i}(a,b)$, whose inverse extends a tuple of filters by the value $d$ on every bridge;
\item $\PH_{G_\Gamma}^{-1}(D^{(r)})\simeq(S^1)^r$, and $H_q(\PH_{G_\Gamma}^{-1}(D^{(r)});\Z)\cong\Z^{\binom rq}$ for $0\le q\le r$ and $0$ for $q>r$;
\item if every $C_i$ is a triangle, then $\PH_{G_\Gamma}^{-1}(D^{(r)})\cong M^r$.
\end{enumerate}
\end{theorem}

\begin{proof}
Write $G=G_\Gamma$ and $G_t=G^f_t$.

\emph{Step 1: the bridges are forced.} Let $f$ lie in the fiber. By Lemma~\ref{lem:read}(i), $\dim H_1(G_t)$ is $0$ for $t<b$ and $r$ for $t\ge b$. By Lemma~\ref{lem:cycles}, $\dim H_1(G_t)$ is the number of cycles contained in $G_t$, and $C_i\subseteq G_t$ exactly when $\max f|_{C_i}\le t$. Hence $\max f|_{C_i}=b$ for every $i$. In degree zero, $\dim H_0(G_t)=r$ for $a\le t<d$ and $1$ for $t\ge d$. For $t\ge b$, $G_t$ contains every cycle, so by Lemma~\ref{lem:components} it has $r-\#\{\eta:f(e_\eta)\le t\}$ components. For $t\in[b,d)$ this number is $r$, so no bridge has value at most $t$; letting $t\to d$ gives $f(e_\eta)\ge d$. At $t=d$ the number is $1$, so all $r-1$ bridges have value at most $d$. Thus $f(e_\eta)=d$ for every $\eta$.

\emph{Step 2: the restrictions lie in the cycle fibers.} By Step~1, $G_{<d}$ contains no bridge, so $G_{<d}\subseteq C_1\cup\dots\cup C_r$ and Lemma~\ref{lem:pieces} applies with $t_*=d$ to $f_i=f|_{C_i}$. Since $\max f_i=b$ and $C_i$ is connected, $(C_i)_t=C_i$ for $t\ge b$, so every right endpoint of a finite interval of $\PH_0(f_i)$ is at most $b<d$. By Lemma~\ref{lem:pieces} such an endpoint would be a right endpoint of $\PH_0(f)$ smaller than $d$, and there is none. So $\PH_0(f_i)$ has no finite intervals, and since $H_0(C_i)\cong\kk$ it consists of one interval $[\min f_i,\infty)$. By Lemma~\ref{lem:pieces} again, the left endpoints of $\PH_0(f)$ below $d$, namely $r$ copies of $a$, are the numbers $\min f_1,\dots,\min f_r$ counted with multiplicity; hence $\min f_i=a$ for all $i$. It follows from Lemma~\ref{lem:read}(i) that $(C_i)_t$ is nonempty and connected for every $t\ge a$. Together with $\max f_i=b$, Lemma~\ref{lem:cyclechar} gives $f_i\in X_{C_i}(a,b)$. This proves~(i).

\emph{Step 3: every tuple extends.} Let $f_i\in X_{C_i}(a,b)$ for each $i$, and define $f$ on $G$ by $f|_{C_i}=f_i$ and $f(e_\eta)=d$. The endpoints of a bridge are cycle vertices, with values at most $b<d$, so $f$ is a filter; its values lie in $[a,d]\subseteq I$. In degree one, Lemma~\ref{lem:cycles} gives $\dim H_1(G_t)=\#\{i:\max f_i\le t\}$, which is $0$ for $t<b$ and $r$ for $t\ge b$, and all structure maps are injective. For $s\ne b$ the map $H_1(G_{<s})\to H_1(G_s)$ is therefore an injection between spaces of equal dimension, hence an isomorphism, while at $s=b$ it is $0\to\kk^r$. By Lemma~\ref{lem:read}(iii) there are $r$ left endpoints at $b$, none elsewhere, and no right endpoints; so $\PH_1(f)=r\{[b,\infty)\}$, and $\PH_q(f)=\varnothing$ for $q\ge2$. In degree zero, for $t<d$ the complex $G_t$ is the disjoint union of the $(C_i)_t$, each empty for $t<a$ and nonempty and connected for $t\ge a$ by Lemma~\ref{lem:cyclechar}. Hence $H_0(G_{<s})\to H_0(G_s)$ is $0\to\kk^r$ at $s=a$ and an isomorphism for $a<s<d$. At $s=d$ the domain is $\kk^r$, the target is $H_0(G)\cong\kk$, and the map is onto, with kernel of dimension $r-1$. After $d$ nothing changes. By Lemma~\ref{lem:read}(iii), $\PH_0(f)$ has $r$ left endpoints, all equal to $a$, and $r-1$ right endpoints, all equal to $d$; since all intervals start at $a$, $\PH_0(f)=\{[a,\infty)\}\sqcup(r-1)\{[a,d)\}$. Thus $f$ lies in the fiber.

\emph{Step 4: conclusion.} The map $\rho$ is a coordinate projection and its proposed inverse is a coordinate inclusion, both continuous. By Steps~1--3 they are mutually inverse, which proves~(ii). Part~(iii) follows from Proposition~\ref{prop:circle}, because a product of homotopy equivalences is a homotopy equivalence and $H_q((S^1)^r;\Z)\cong\Z^{\binom rq}$ by the K\"unneth formula~\cite[Section~3.B]{Hatcher}. Part~(iv) follows from~(ii) and Proposition~\ref{prop:mobius}.
\end{proof}

Theorem~\ref{thm:A} is Theorem~\ref{thm:tree}(ii)--(iv). The proof uses $a<b<d$ in two places: $b<d$ makes every vertex present while $r$ components must survive, and the absence of finite degree-zero intervals ending before $d$ rules out internal mergers inside a cycle.

\subsection{Planar examples}\label{ssec:planar}
The construction can be carried out with small, planar, bounded-degree graphs, so the failure of the conjecture is not a matter of complicated graphs.

\begin{corollary}[Planar examples]\label{cor:planar}
For every $r\ge1$ there is a connected planar graph with $3r$ vertices, $4r-1$ edges and maximum degree at most three, and a barcode, whose fiber is homeomorphic to $M^r$; this fiber has $H_r(\,\cdot\,;\Z)\cong\Z$. In particular, persistence fibers of connected graphs can have nonzero homology in every degree.
\end{corollary}

\begin{figure}[t]
\centering
\begin{tikzpicture}[x=0.95cm,y=0.95cm,lab/.style={font=\scriptsize},on/.style={circle,fill=black,inner sep=1.3pt},mid/.style={circle,draw=black,fill=white,inner sep=1.5pt}]
\foreach \i/\x in {1/0,2/2.2,3/4.4}{
 \coordinate (L\i) at (\x,0); \coordinate (R\i) at (\x+1.2,0); \coordinate (A\i) at (\x+0.6,0.95);
 \draw[thick] (L\i)--(R\i)--(A\i)--cycle; \foreach \v in {L\i,R\i,A\i}{\node[on] at (\v) {};}
 \node[lab] at (\x+0.6,0.32) {$T_\i$};}
\draw[thick,red!70!black] (R1)--(L2) (R2)--(L3);
\node[lab,anchor=east] at (-0.3,0.45) {$G_\Gamma$};
\begin{scope}[yshift=-1.9cm]
\foreach \i/\x in {1/0,2/2.6,3/5.2}{
 \coordinate (L\i) at (\x,0); \coordinate (R\i) at (\x+1.2,0); \coordinate (A\i) at (\x+0.6,0.95);
 \draw[thick] (L\i)--(R\i)--(A\i)--cycle; \foreach \v in {L\i,R\i,A\i}{\node[on] at (\v) {};}
 \node[lab] at (\x+0.6,0.32) {$T_\i$};}
\draw[thick,red!70!black] (R1)--(L2) (R2)--(L3);
\node[mid,label={[lab]below:$w_{\{1,2\}}$}] at (1.9,0) {};
\node[mid,label={[lab]below:$w_{\{2,3\}}$}] at (4.5,0) {};
\node[lab,anchor=east] at (-0.3,0.45) {$\Ghat_\Gamma$};
\end{scope}
\end{tikzpicture}
\caption{Top: the planar graph of Corollary~\ref{cor:planar} for $r=3$, with $\Gamma$ the path $1-2-3$ and the two bridges of $T_2$ at distinct vertices, so that every vertex has degree two or three. Its fiber over $D^{(3)}(1,2,3)$ is homeomorphic to $M^3$. Bottom: the subdivided graph $\Ghat_\Gamma$ of Construction~\ref{con:sub}; in the lower-star fiber over $D^{(3)}(a,b,d)$ every new vertex $w_\eta$ has value $d$ and the fiber is homeomorphic to $(S^1)^3$ (Theorem~\ref{thm:lowerstar}).}
\label{fig:chain}
\end{figure}
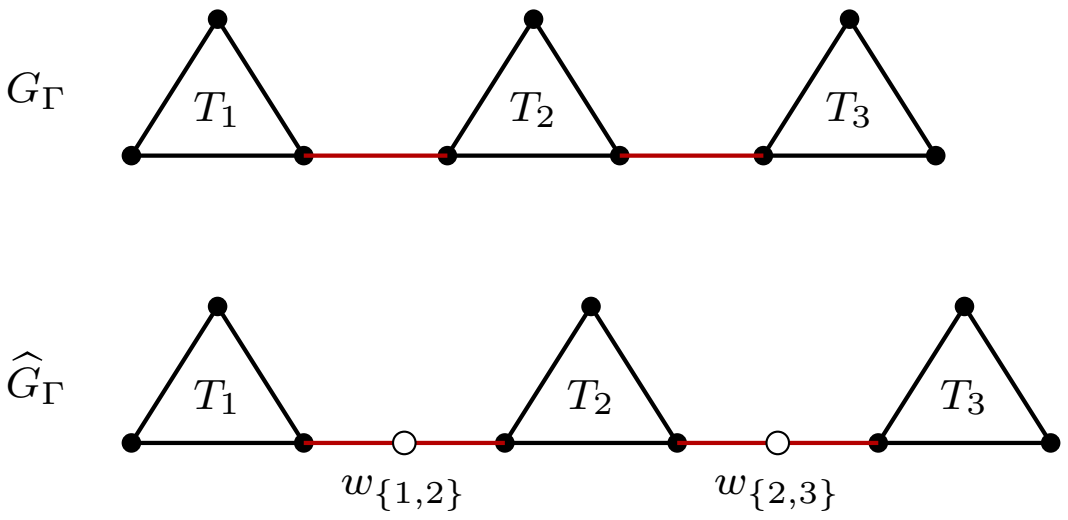

\begin{proof}
Take triangles $T_1,\dots,T_r$, let $\Gamma$ be the path $1-2-\dots-r$, and attach the bridges $e_{\{i-1,i\}}$ and $e_{\{i,i+1\}}$ at two distinct vertices of $T_i$ for $1<i<r$. For $r\ge2$ every vertex then has degree two or three, and for $r=1$ the graph is a triangle, of maximum degree two; in all cases the graph is planar (Figure~\ref{fig:chain}). Apply Theorem~\ref{thm:tree} with $D^{(r)}(1,2,3)$.
\end{proof}

\begin{example}[Six vertices]\label{ex:dumbbell}
Let $r=2$, let $\Gamma$ be the single edge $\{1,2\}$, and let $G_\Gamma$ have vertices $0,\dots,5$ and edges $01,12,02,34,45,35,03$ (Figure~\ref{fig:dumbbell}): the unfilled triangles $T_1$ and $T_2$, that is, the $3$-cycles on the vertex sets $\{0,1,2\}$ and $\{3,4,5\}$, joined by the bridge $03$. For the normalized barcode
\[
D^{(2)}_0(1,2,3)=\{[1,\infty),[1,3)\},\qquad D^{(2)}_1(1,2,3)=\{[2,\infty),[2,\infty)\},
\]
every filter in the fiber gives the bridge the value $3$, and the fiber is homeomorphic to $M\times M$. It is homotopy equivalent to $S^1\times S^1$, with Betti numbers $(1,2,1)$ over every field and $H_2(\,\cdot\,;\Z)\cong\Z$. The fiber is a compact $4$-manifold with boundary, so it is not homeomorphic to a torus; only its homotopy type is that of $S^1\times S^1$. No minimality is claimed for six vertices.
\end{example}

\begin{figure}[t]
\centering
\begin{tikzpicture}[vtx/.style={circle,fill=black,inner sep=1.5pt},lab/.style={font=\small}]
\begin{scope}
\node[vtx,label={[lab]above:$0$}] (v0) at (0,0) {};
\node[vtx,label={[lab]left:$1$}] (v1) at (-1.3,0.85) {};
\node[vtx,label={[lab]left:$2$}] (v2) at (-1.3,-0.85) {};
\node[vtx,label={[lab]above:$3$}] (v3) at (1.8,0) {};
\node[vtx,label={[lab]right:$4$}] (v4) at (3.1,0.85) {};
\node[vtx,label={[lab]right:$5$}] (v5) at (3.1,-0.85) {};
\draw[thick] (v0)--(v1)--(v2)--(v0);
\draw[thick] (v3)--(v4)--(v5)--(v3);
\draw[very thick,red!70!black] (v0)-- node[below,lab,black]{$f(03)=3$} (v3);
\node[lab] at (-0.85,-1.35) {$T_1$};
\node[lab] at (2.65,-1.35) {$T_2$};
\end{scope}
\begin{scope}[xshift=6.0cm,yshift=-0.2cm]
\draw[->] (0,-1.25) -- (4.4,-1.25) node[right,lab]{$t$};
\foreach \x/\l in {0.4/1,1.6/2,2.8/3} {\draw (\x,-1.2)--(\x,-1.3) node[below,lab]{$\l$}; \draw[gray!35] (\x,-1.15)--(\x,1.35);}
\node[lab,anchor=east] at (-0.15,0.95) {$D^{(2)}_0$};
\node[lab,anchor=east] at (-0.15,-0.45) {$D^{(2)}_1$};
\draw[thick,->] (0.4,1.2)--(4.2,1.2); \fill (0.4,1.2) circle (1.6pt);
\draw[thick] (0.4,0.75)--(2.8,0.75); \fill (0.4,0.75) circle (1.6pt); \draw[fill=white] (2.8,0.75) circle (1.6pt);
\draw[thick,->,blue!70!black] (1.6,-0.2)--(4.2,-0.2); \fill[blue!70!black] (1.6,-0.2) circle (1.6pt);
\draw[thick,->,blue!70!black] (1.6,-0.65)--(4.2,-0.65); \fill[blue!70!black] (1.6,-0.65) circle (1.6pt);
\end{scope}
\end{tikzpicture}
\caption{The graph of Example~\ref{ex:dumbbell}: two unfilled triangles joined by the bridge $03$, and the barcode $D^{(2)}(1,2,3)$. Both degree-one intervals begin at $2$, before the finite degree-zero interval ends at $3$. This forces $f(03)=3$ for every filter in the fiber, which is homeomorphic to $M\times M$.}
\label{fig:dumbbell}
\end{figure}
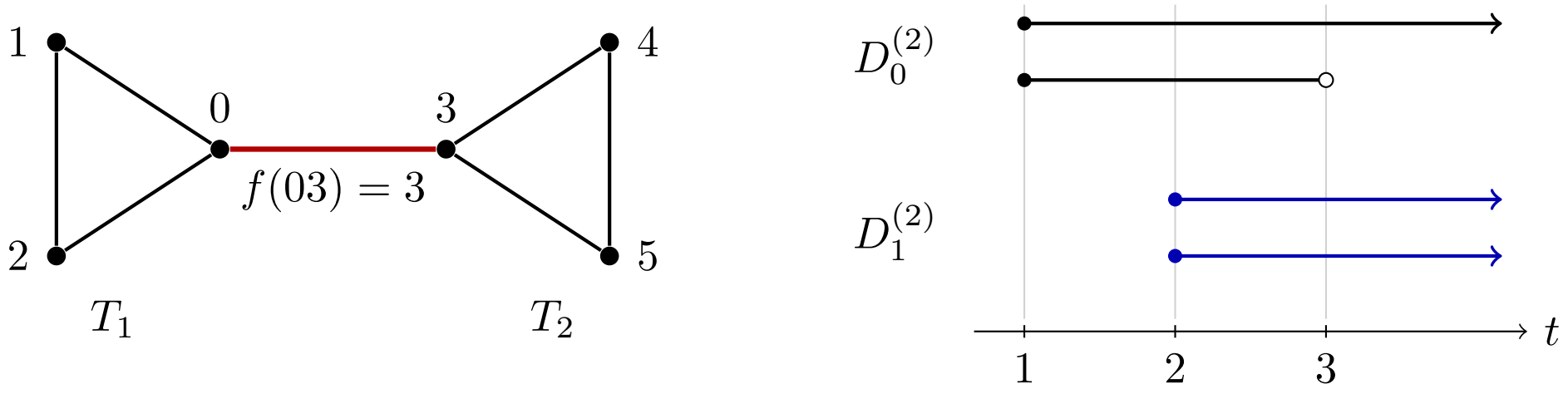

\begin{figure}[t]
\centering
\begin{tikzpicture}[x=0.62cm,y=0.62cm,lab/.style={font=\small},on/.style={circle,fill=black,inner sep=1.3pt},off/.style={circle,draw=gray!70,fill=white,inner sep=1.3pt}]
\newcommand{\dumb}[4]{%
 \begin{scope}[xshift=#1]
 \coordinate (v0) at (0,0); \coordinate (v1) at (-1.3,0.85); \coordinate (v2) at (-1.3,-0.85);
 \coordinate (v3) at (1.8,0); \coordinate (v4) at (3.1,0.85); \coordinate (v5) at (3.1,-0.85);
 \draw[#2] (v0)--(v1)--(v2)--(v0); \draw[#2] (v3)--(v4)--(v5)--(v3);
 \draw[#3] (v0)--(v3);
 \node[on] at (v0) {}; \node[on] at (v3) {};
 \foreach \v in {v1,v2,v4,v5}{\node[#4] at (\v) {};}
 \end{scope}}
\dumb{0cm}{gray!60,dashed}{gray!60,dashed}{off}
\dumb{4.2cm}{thick}{gray!60,dashed}{on}
\dumb{8.4cm}{thick}{thick,red!70!black}{on}
\node[lab] at (0.9,-1.9) {$t\in[1,2)$}; \node[lab] at (0.9,-2.7) {$\beta_0=2,\ \beta_1=0$};
\node[lab] at (7.67,-1.9) {$t\in[2,3)$}; \node[lab] at (7.67,-2.7) {$\beta_0=2,\ \beta_1=2$};
\node[lab] at (14.45,-1.9) {$t\ge3$}; \node[lab] at (14.45,-2.7) {$\beta_0=1,\ \beta_1=2$};
\end{tikzpicture}
\caption{Sublevel complexes of one filter in the fiber of Example~\ref{ex:dumbbell}: vertices $0$ and $3$ have value $1$, all other simplices of the triangles have value $2$, and the bridge has value $3$; absent simplices are dashed. On $[2,3)$ both cycles are complete while two components must remain, so the bridge cannot be present; at $3$ the components must merge, so the bridge enters exactly then. This is Step~1 of the proof of Theorem~\ref{thm:tree}.}
\label{fig:sublevel}
\end{figure}
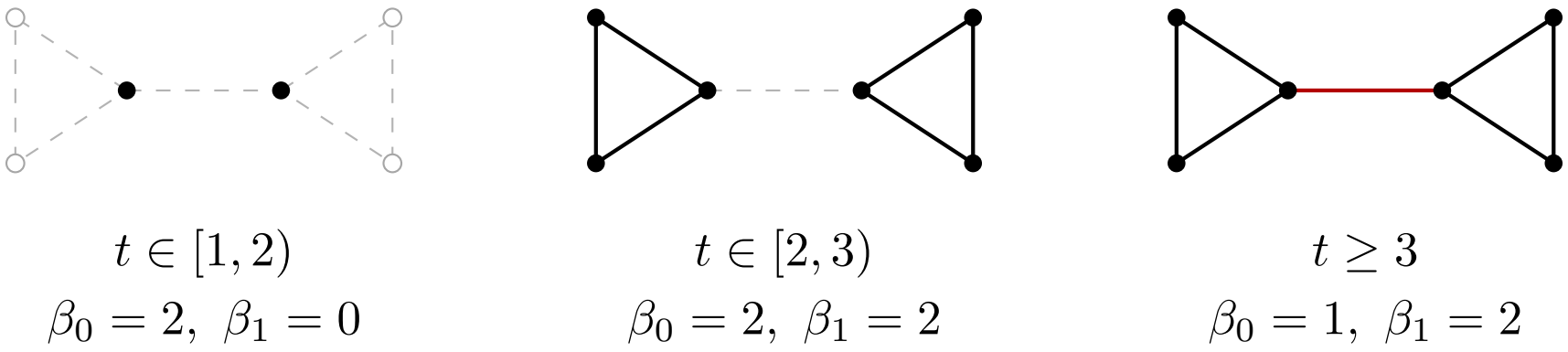

\begin{remark}\label{rem:LHPcomp}
The six-vertex graph of Example~\ref{ex:dumbbell} appears among the graphs homotopy equivalent to a wedge of two circles in~\cite{LHP} (Figure~6 of the journal version, Figure~8 of arXiv:2110.14676v1), where five barcodes are tested. In each of them either there is no finite degree-zero interval, or the finite degree-zero interval ends before at least one degree-one interval begins. The barcode $D^{(2)}(1,2,3)$ has the opposite order: both cycles are born before the components merge. This order is what Step~1 of the proof of Theorem~\ref{thm:tree} uses (Figure~\ref{fig:sublevel}); when a merger precedes the completion of a cycle, the bridge-forcing argument of Theorem~\ref{thm:tree} no longer applies directly.
\end{remark}

\section{Lower-star filters: Theorem~\ref{thm:B}}\label{sec:lowerstar}

Theorem~\ref{thm:B} is the lower-star counterpart of Theorem~\ref{thm:A}. In the lower-star model a bridge between two triangle vertices enters with its later endpoint, so it cannot be postponed past the cycle births; subdividing each bridge once restores the forcing argument of Section~\ref{sec:tree}, with the new vertex playing the role of the bridge.

\subsection{Subdivided trees of triangles}\label{ssec:subdivided}
The graph is the triangle case of Construction~\ref{con:tree} with every bridge replaced by a path of length two.

\begin{construction}\label{con:sub}
Let $T_1,\dots,T_r$ be pairwise vertex-disjoint triangles and $\Gamma$ a tree on $[r]$. For each $\eta=\{i,j\}\in E(\Gamma)$ choose $u\in T_i$ and $u'\in T_j$, add a new vertex $w_\eta$, and add the edges $uw_\eta$ and $w_\eta u'$. The resulting graph is $\Ghat_\Gamma$. It has $3r+(r-1)=4r-1$ vertices and $3r+2(r-1)=5r-2$ edges, is connected, and has first Betti number $r$. If $\Gamma$ is a path and consecutive attachments use distinct vertices of each interior triangle, $\Ghat_\Gamma$ is planar of maximum degree at most three (Figure~\ref{fig:chain}).
\end{construction}

Lemma~\ref{lem:cycles} applies to $\Ghat_\Gamma$ and its triangles, since its first Betti number is $r$. For components, the analogue of Lemma~\ref{lem:components} concerns induced subgraphs, which are the sublevel complexes of lower-star filters.

\begin{lemma}[Components after subdivision]\label{lem:components2}
Let $L\subseteq\Ghat_\Gamma$ be an induced subgraph containing every vertex of every triangle. Then $L$ has exactly $r-\#\{\eta:w_\eta\in L\}$ connected components.
\end{lemma}

\begin{proof}
Since $L$ is induced, it contains every triangle. If $w_\eta\in L$ for $\eta=\{i,j\}$, both neighbors of $w_\eta$ are triangle vertices and lie in $L$, so both edges at $w_\eta$ lie in $L$ and $w_\eta$ joins $T_i$ to $T_j$; if $w_\eta\notin L$, neither edge at $w_\eta$ lies in $L$. The proof of Lemma~\ref{lem:components} applies verbatim with the path through $w_\eta$ in place of $e_\eta$.
\end{proof}

\subsection{The theorem}\label{ssec:lowerstarthm}
The statement includes the forced values of the new vertices.

\begin{theorem}[Lower-star fibers]\label{thm:lowerstar}
Let $\Ghat_\Gamma$ be as in Construction~\ref{con:sub}, let $a<b<d$, and let $I$ contain $a$ and $d$. Every lower-star filter $f_x$ in $\PH_{\Ghat_\Gamma}^{-1}(D^{(r)}(a,b,d))$ satisfies $x_{w_\eta}=d$ for every $\eta$, and
\[
\Low_I(\Ghat_\Gamma)\cap\PH_{\Ghat_\Gamma}^{-1}\bigl(D^{(r)}\bigr)\longrightarrow Y(a,b)^r,\qquad f_x\longmapsto\bigl(x|_{T_1},\dots,x|_{T_r}\bigr),
\]
is a homeomorphism. In particular the lower-star fiber is homeomorphic to $(S^1)^r$.
\end{theorem}

\begin{proof}
Let $x$ be vertex values with $f=f_x$ in the fiber, and write $\Ghat_t$ for its sublevel complexes; these are induced subgraphs. As in Step~1 of the proof of Theorem~\ref{thm:tree}, Lemmas~\ref{lem:read}(i) and~\ref{lem:cycles} give $\max_{v\in T_i}x_v=b$ for every $i$, since $T_i\subseteq\Ghat_t$ exactly when all vertices of $T_i$ have value at most $t$. So for $t\ge b$ the complex $\Ghat_t$ contains every triangle vertex, and by Lemma~\ref{lem:components2} it has $r-\#\{\eta:x_{w_\eta}\le t\}$ components. The degree-zero barcode requires $r$ components for every $t\in[b,d)$, so $x_{w_\eta}>t$ for all such $t$ and hence $x_{w_\eta}\ge d$; it requires one component at $d$, so $x_{w_\eta}\le d$. Thus $x_{w_\eta}=d$ for every $\eta$.

Hence $\Ghat_{<d}$ contains no vertex $w_\eta$ and no edge incident to one, since such an edge has value at least $x_{w_\eta}=d$. Lemma~\ref{lem:pieces} applies with $t_*=d$ to the lower-star filters $f|_{T_i}=f_{x|_{T_i}}$, and the argument of Step~2 of the proof of Theorem~\ref{thm:tree} gives $f|_{T_i}\in X_{T_i}(a,b)$. By Lemma~\ref{lem:hexagon}, $x|_{T_i}\in Y(a,b)$.

Conversely, let $x|_{T_i}\in Y(a,b)$ for each $i$ and $x_{w_\eta}=d$. For $t<d$, $\Ghat_t$ is the disjoint union of the induced subgraphs $(T_i)_t$, each empty for $t<a$ and connected for $t\ge a$. At $t=d$ every vertex $w_\eta$ enters together with both of its edges, so $\Ghat_d=\Ghat_\Gamma$ is connected, the map $H_0(\Ghat_{<d})\cong\kk^r\to H_0(\Ghat_d)\cong\kk$ is onto, and its kernel has dimension $r-1$; no new class is born at $d$. In degree one, Lemma~\ref{lem:cycles} gives $r$ births at $b$ and no deaths. Exactly as in Step~3 of the proof of Theorem~\ref{thm:tree}, $\PH(f_x)=D^{(r)}(a,b,d)$.

The map in the statement and the map inserting the value $d$ at every $w_\eta$ are continuous and mutually inverse, and restriction to vertices identifies lower-star filters with vertex values (Definition~\ref{def:basic}(vi)). The last assertion follows from Lemma~\ref{lem:hexagon}.
\end{proof}

Theorem~\ref{thm:B} is Theorem~\ref{thm:lowerstar}. For $r=2$ the graph has seven vertices and eight edges, and the lower-star fiber is homeomorphic to $S^1\times S^1$.

\begin{remark}\label{rem:subdivision}
Without subdivision the lower-star fiber is empty for $r\ge2$. On $G_\Gamma$ a bridge $uu'$ has lower-star value $\max(x_u,x_{u'})$. If $f_x$ were in the fiber over $D^{(r)}(a,b,d)$, all triangle vertices would have values at most $b$, so every bridge would be present at time $b$, and $G_b$ would be connected by Lemma~\ref{lem:components}, contradicting the $r\ge2$ components required at $b$.
\end{remark}

\section{Distinct endpoints: Theorem~\ref{thm:C}}\label{sec:generic}

Theorem~\ref{thm:C} treats the explicit barcodes $B^{(r)}$ of~\eqref{eq:Br}, whose finite endpoints are pairwise distinct; the proof uses that all degree-zero births precede all degree-one births, which precede all deaths, and that the deaths occur in the order of the corresponding births. For the barcodes $B^{(r)}$, the fiber decomposes into products indexed by assignments of the endpoints: each cycle must be assigned a degree-zero birth and a degree-one birth, and each bridge a death; for $r=1$ there is a single assignment and a single component. The elder rule restricts the first assignment to orderings of the tree with connected initial segments, and on each admissible assignment the fiber is again a product of single-cycle fibers.

\subsection{Orderings with connected prefixes}\label{ssec:prefix}
The combinatorial input is a class of orderings of the vertices of a tree, and a canonical edge attached to each step of such an ordering.

\begin{definition}\label{def:prefix}
Let $\Gamma$ be a tree with $r$ vertices. A bijection $\alpha$ from the vertex set of $\Gamma$ onto $[r]$ is a \emph{connected-prefix ordering} of $\Gamma$ if, for every $k\in[r]$, the set $\alpha^{-1}(\{1,\dots,k\})$ spans a connected subgraph of $\Gamma$, that is, the subgraph it induces is connected. The number of connected-prefix orderings is $c(\Gamma)$; in particular $c(\Gamma)=1$ if $\Gamma$ has one vertex. A \emph{leaf} is a vertex of degree one; for a leaf $\ell$, $\Gamma-\ell$ is the tree obtained by deleting $\ell$ and its edge. A \emph{path} is a tree of maximum degree at most two, and a \emph{star} is a tree with a vertex adjacent to all others.
\end{definition}

\begin{lemma}[Connected-prefix orderings]\label{lem:prefix}
Let $\alpha$ be a connected-prefix ordering of a tree $\Gamma$ with $r$ vertices.
\begin{enumerate}
\item For every $k\in\{2,\dots,r\}$ there is exactly one edge $\eta^\alpha_k\in E(\Gamma)$ joining $\alpha^{-1}(k)$ to a vertex of $\alpha^{-1}(\{1,\dots,k-1\})$, and $k\mapsto\eta^\alpha_k$ is a bijection $\{2,\dots,r\}\to E(\Gamma)$.
\item If $r\ge2$, then $\alpha^{-1}(r)$ is a leaf of $\Gamma$. Conversely, for every leaf $\ell$, connected-prefix orderings of $\Gamma$ with $\alpha^{-1}(r)=\ell$ correspond bijectively to connected-prefix orderings of $\Gamma-\ell$. Hence $c(\Gamma)=\sum_{\ell}c(\Gamma-\ell)$, the sum running over the leaves of $\Gamma$.
\item If $\Gamma$ is a path, $c(\Gamma)=2^{r-1}$. If $\Gamma$ is a star and $r\ge2$, $c(\Gamma)=2\,(r-1)!$.
\item For a vertex $v$ and a vertex $u$ of $\Gamma$, let $s_v(u)$ be the number of vertices of the subtree hanging from $u$ when $\Gamma$ is rooted at $v$, that is, of the vertices $z$ such that the path from $v$ to $z$ passes through $u$. Then
\[
c(\Gamma)=\sum_{v}\frac{r!}{\prod_{u}s_v(u)},
\]
where $v$ and $u$ range over the vertices of $\Gamma$.
\end{enumerate}
\end{lemma}

\begin{proof}
(i) The set $\alpha^{-1}(\{1,\dots,k\})$ spans a connected subgraph with at least two vertices, so $\alpha^{-1}(k)$ has a neighbor in $\alpha^{-1}(\{1,\dots,k-1\})$. If it had two, the two edges and a path between the neighbors inside the connected set $\alpha^{-1}(\{1,\dots,k-1\})$ would form a cycle in $\Gamma$. The edge $\eta^\alpha_k$ determines $k$, as the larger of the labels of its endpoints, so the map is injective; since $|E(\Gamma)|=r-1$, it is bijective.

(ii) The complement of $\alpha^{-1}(r)$ in the vertex set is $\alpha^{-1}(\{1,\dots,r-1\})$ and spans a connected subgraph, and deleting a vertex of degree at least two disconnects a tree; so $\alpha^{-1}(r)$ is a leaf. Restricting $\alpha$ to $\Gamma-\ell$ preserves the prefix condition for $k\le r-1$, and conversely any connected-prefix ordering of $\Gamma-\ell$ extends by $\alpha(\ell)=r$, the last prefix being the whole vertex set.

(iii) A path with $r\ge2$ vertices has two leaves, and deleting either leaves a path; so $c=2c'$ with $c'$ the value for $r-1$, and $c=1$ for $r=1$. A star with $r\ge3$ vertices has $r-1$ leaves, and deleting one leaves a star with $r-1$ vertices; for $r=2$ the star is a path with $c=2$. Hence, for $r\ge3$, the value for the star with $r$ vertices is $(r-1)(r-2)\cdots2$ times the value $2$ for $r=2$, that is, $2\,(r-1)!$; for $r=2$ the formula also gives $2$.

(iv) Fix $v$ and root $\Gamma$ at $v$; the parent of a vertex $z\ne v$ is its neighbor on the path from $v$ to $z$. Let $\alpha$ be a connected-prefix ordering with $\alpha(v)=1$, and let $z=\alpha^{-1}(k)$ with $k\ge2$. By~(i), $z$ has a neighbor $y$ in the connected set $\alpha^{-1}(\{1,\dots,k-1\})$, which contains $v$ and therefore the path from $v$ to $y$. If $y$ were a child of $z$, that path would pass through $z$, which is not in the set; so $y$ is the parent of $z$. Hence every vertex comes after its parent. Conversely, an ordering starting at $v$ in which every vertex comes after its parent has connected prefixes, since each new vertex is adjacent to its parent. So the connected-prefix orderings with first vertex $v$ are the linear extensions of the order in which every vertex precedes its descendants. For a rooted tree with $n$ vertices whose root has subtrees with $n_1,\dots,n_m$ vertices, a linear extension is the root followed by an interleaving of linear extensions of the subtrees, so by induction on $n$ the number of linear extensions is
\[
\frac{(n-1)!}{n_1!\cdots n_m!}\prod_{j=1}^m\frac{n_j!}{\prod_{u\text{ in subtree }j}s_v(u)}=\frac{n!}{\prod_us_v(u)},
\]
because the root contributes the factor $s_v(v)=n$. Summing over $v$ gives the formula. For a path with the root in position $p$ it gives $\binom{r-1}{p-1}$, and the sum over $p$ is $2^{r-1}$, in agreement with~(iii).
\end{proof}

\begin{figure}[t]
\centering
\begin{tikzpicture}[x=0.62cm,y=0.62cm,lab/.style={font=\scriptsize},on/.style={circle,fill=black,inner sep=1.1pt},lbl/.style={circle,draw=black,inner sep=0.8pt,font=\scriptsize}]
\begin{scope}
\draw[->] (0.3,-0.9)--(10.2,-0.9) node[right,lab]{$t$};
\foreach \t in {1,...,9}{\draw (\t,-0.85)--(\t,-0.95) node[below,lab]{$\t$};}
\draw[thick,->] (1,3.6)--(10,3.6); \fill (1,3.6) circle (1.6pt);
\draw[thick] (2,3.1)--(7,3.1); \fill (2,3.1) circle (1.6pt); \draw[fill=white] (7,3.1) circle (1.6pt);
\draw[thick] (3,2.6)--(8,2.6); \fill (3,2.6) circle (1.6pt); \draw[fill=white] (8,2.6) circle (1.6pt);
\draw[thick,blue!70!black,->] (4,1.4)--(10,1.4); \fill[blue!70!black] (4,1.4) circle (1.6pt);
\draw[thick,blue!70!black,->] (5,0.9)--(10,0.9); \fill[blue!70!black] (5,0.9) circle (1.6pt);
\draw[thick,blue!70!black,->] (6,0.4)--(10,0.4); \fill[blue!70!black] (6,0.4) circle (1.6pt);
\node[lab,anchor=east] at (0.6,3.1) {$B^{(3)}_0$}; \node[lab,anchor=east] at (0.6,0.9) {$B^{(3)}_1$};
\end{scope}
\begin{scope}[xshift=7.4cm,yshift=1.65cm]
\foreach \i/\x/\l in {1/0/2,2/3.2/1,3/6.4/3}{
 \coordinate (L\i) at (\x,0); \coordinate (R\i) at (\x+1.8,0); \coordinate (A\i) at (\x+0.9,1.55);
 \draw[thick] (L\i)--(R\i)--(A\i)--cycle; \node[lbl] at (\x+0.9,0.5) {$\l$};}
\draw[thick,red!70!black] (R1)-- node[above,lab,black]{$7$} (L2) (R2)-- node[above,lab,black]{$8$} (L3);
\node[lab,anchor=west] at (-0.4,-0.65) {admissible: prefixes $\{1\},\{1,2\},\{1,2,3\}$ connected};
\end{scope}
\begin{scope}[xshift=7.4cm,yshift=-0.55cm]
\foreach \i/\x/\l in {1/0/1,2/3.2/3,3/6.4/2}{
 \coordinate (L\i) at (\x,0); \coordinate (R\i) at (\x+1.8,0); \coordinate (A\i) at (\x+0.9,1.55);
 \draw[thick] (L\i)--(R\i)--(A\i)--cycle; \node[lbl] at (\x+0.9,0.5) {$\l$};}
\draw[thick,gray] (R1)-- node[above,lab,black]{?} (L2) (R2)-- node[above,lab,black]{?} (L3);
\node[lab,anchor=west] at (-0.4,-0.65) {not admissible: prefix $\{1,2\}$ disconnected};
\end{scope}
\end{tikzpicture}
\caption{Theorem~\ref{thm:generic} for a path of three triangles. Left: the barcode $B^{(3)}$, with degree-zero intervals in black and degree-one intervals in blue. Right: the circled numbers are the labels $\alpha(i)$, the births of the degree-zero intervals carried by the triangles. In the upper labeling the elder rule is satisfied by giving the bridges the values $7$ and $8$. In the lower labeling the triangle with label $2$ is joined to the one with label $1$ only through the one with label $3$, so the first merger, at time $7$, would end the interval born at $3$ instead of the one born at $2$; no bridge values realize $B^{(3)}$.}
\label{fig:prefix}
\end{figure}
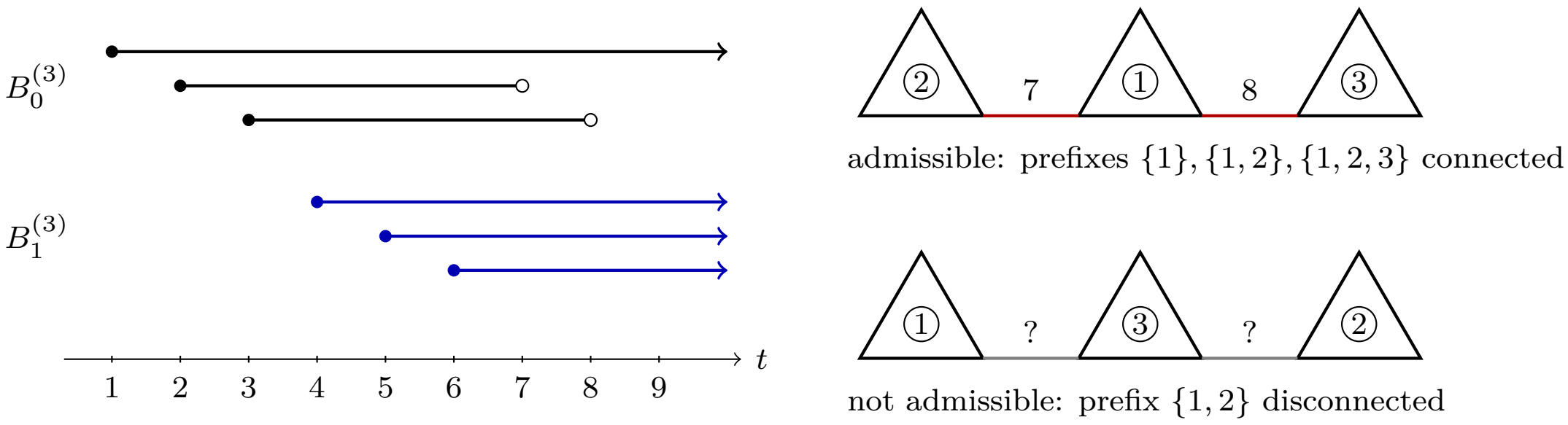

\subsection{The theorem}\label{ssec:genericthm}
The barcode is $B^{(r)}$ from~\eqref{eq:Br}; Figure~\ref{fig:prefix} shows the case $r=3$. For a connected-prefix ordering $\alpha$ of $\Gamma$ and a bijection $\omega:[r]\to\{r+1,\dots,2r\}$, define
\[
\Upsilon_{\alpha,\omega}=\bigl\{f\in\Filt_I(G_\Gamma):\ f|_{C_i}\in X_{C_i}(\alpha(i),\omega(i))\ \forall i,\ \ f(e_{\eta^\alpha_k})=2r+k-1\ \ \forall k\in\{2,\dots,r\}\bigr\}.
\]

\begin{theorem}[Distinct endpoints]\label{thm:generic}
Let $G_\Gamma$ be as in Construction~\ref{con:tree} and let $I\supseteq[1,3r-1]$.
\begin{enumerate}
\item $\PH_{G_\Gamma}^{-1}(B^{(r)})$ is the disjoint union of the sets $\Upsilon_{\alpha,\omega}$, over the $c(\Gamma)\,r!$ pairs $(\alpha,\omega)$, and each $\Upsilon_{\alpha,\omega}$ is open and closed in the fiber.
\item Restriction to the cycles is a homeomorphism $\Upsilon_{\alpha,\omega}\to\prod_iX_{C_i}(\alpha(i),\omega(i))$. Each $\Upsilon_{\alpha,\omega}$ is nonempty, connected and homotopy equivalent to $(S^1)^r$, and it is homeomorphic to $M^r$ if all cycles are triangles.
\item The fiber has exactly $c(\Gamma)\,r!$ connected components, and $H_q(\PH_{G_\Gamma}^{-1}(B^{(r)});\Z)\cong\Z^{c(\Gamma)\,r!\binom rq}$ for $0\le q\le r$.
\item If all cycles are triangles, the lower-star fiber of $\Ghat_\Gamma$ over $B^{(r)}$ is the disjoint union, over the same pairs $(\alpha,\omega)$, of the sets of vertex values $x$ with $x|_{T_i}\in Y(\alpha(i),\omega(i))$ for all $i$ and $x_{w_{\eta^\alpha_k}}=2r+k-1$ for $2\le k\le r$; it is homeomorphic to the disjoint union of $c(\Gamma)\,r!$ copies of $(S^1)^r$.
\end{enumerate}
\end{theorem}

\begin{proof}
Write $G=G_\Gamma$, $G_t=G^f_t$, and $f_i=f|_{C_i}$.

\emph{Step 1: cycle maxima and bridge values.} Let $f$ lie in the fiber. By Lemmas~\ref{lem:read}(i) and~\ref{lem:cycles}, $\#\{i:\max f_i\le t\}=\#\{k:r+k\le t\}$ for all $t$, so $\omega(i)=\max f_i$ defines a bijection $[r]\to\{r+1,\dots,2r\}$. In particular every vertex is present at time $2r$. In degree zero, the intervals alive at $t\ge2r$ are $[1,\infty)$ and those $[k,2r+k-1)$ with $2r+k-1>t$, so $\dim H_0(G_t)=r-\#\{k\in\{2,\dots,r\}:2r+k-1\le t\}$. By Lemma~\ref{lem:components}, $\dim H_0(G_t)=r-\#\{\eta:f(e_\eta)\le t\}$ for $t\ge2r$. Comparing at $t=2r$ shows that no bridge has value at most $2r$, and comparing for all $t\ge2r$ shows that the bridge values are $2r+1,\dots,3r-1$, each taken by exactly one bridge.

\emph{Step 2: cycle minima.} By Step~1, $G_{<2r+1}\subseteq C_1\cup\dots\cup C_r$, and Lemma~\ref{lem:pieces} applies with $t_*=2r+1$. As in Step~2 of the proof of Theorem~\ref{thm:tree}, every right endpoint of $\PH_0(f_i)$ would be at most $\max f_i\le2r$ and hence a right endpoint of $\PH_0(f)$ below $2r+1$, of which there are none. So $\PH_0(f_i)=\{[\min f_i,\infty)\}$, and the left endpoints of $\PH_0(f)$ below $2r+1$, which are $1,\dots,r$ once each, are the numbers $\min f_i$. Thus $\alpha(i)=\min f_i$ defines a bijection $[r]\to[r]$, $(C_i)_t$ is connected for $t\ge\alpha(i)$, and Lemma~\ref{lem:cyclechar} gives $f_i\in X_{C_i}(\alpha(i),\omega(i))$; note $\alpha(i)\le r<\omega(i)$.

\emph{Step 3: the elder rule.} Call $C_{\alpha^{-1}(k)}$ the block with label $k$. A vertex has value less than $k$ only if it lies in a block with label less than $k$, and each such block contains a vertex of value equal to its label. Fix $k\ge2$. For $t\in[k,2r+1)$ no bridge is present, so the component of $G_t$ containing the minimum vertex of the block with label $k$ lies in that block; it meets $G_k$ but not $G_{<k}$. For $t\ge2r$, every block lies in $G_t$; then a component of $G_t$ meets $G_{<k}$ if and only if it contains a block with label less than $k$, and it meets $G_k$ if and only if it contains a block with label at most $k$, so every component meeting $G_k$ meets $G_{<k}$ exactly when the component containing the block with label $k$ contains a block with smaller label. By Lemma~\ref{lem:elder}, applied to the unique interval of $\PH_0(f)$ with left endpoint $k$,
\begin{equation}\label{eq:elder}
2r+k-1=\min\Bigl\{t\ge2r:\ \begin{array}{@{}l@{}}\text{the component of $G_t$ containing the block with}\\ \text{label $k$ contains a block with smaller label}\end{array}\Bigr\}.
\end{equation}
For the interval $[1,\infty)$ no condition arises. We show by induction on $k\in[r]$ that $\alpha^{-1}(\{1,\dots,k\})$ spans a connected subgraph of $\Gamma$ and that the bridges with value at most $2r+k-1$ are exactly the $e_{\eta^\alpha_j}$ with $2\le j\le k$, which connect the blocks with labels $1,\dots,k$ into one component while every other block forms a component by itself. For $k=1$ there are no such bridges. Let $k\ge2$ and assume the claim for $k-1$. At time $2r+k-1$ exactly one new bridge appears, by Step~1. Just before, the block with label $k$ is a component by itself, and at time $2r+k-1$ it lies, by~\eqref{eq:elder}, in a component containing a block of smaller label. If the new bridge were not incident to the block with label $k$, that block would still be a component by itself; and if its other endpoint lay in a block with label greater than $k$, which by the induction hypothesis is a component by itself, the new component would contain no smaller label. Hence the new bridge joins the block with label $k$ to a block with label less than $k$, all of which lie in the component of label $1$. So $\alpha^{-1}(k)$ is adjacent in $\Gamma$ to the connected set $\alpha^{-1}(\{1,\dots,k-1\})$, the prefix $\alpha^{-1}(\{1,\dots,k\})$ is connected, the edge joining them is unique by the argument of Lemma~\ref{lem:prefix}(i), and the new bridge is $e_{\eta^\alpha_k}$; the claim holds for $k$. Consequently $\alpha$ is a connected-prefix ordering and $f\in \Upsilon_{\alpha,\omega}$.

\emph{Step 4: every $\Upsilon_{\alpha,\omega}$ lies in the fiber.} Let $\alpha$ be a connected-prefix ordering, $\omega$ a bijection, $f_i\in X_{C_i}(\alpha(i),\omega(i))$, and define $f$ by $f|_{C_i}=f_i$ and $f(e_{\eta^\alpha_k})=2r+k-1$; this covers every bridge by Lemma~\ref{lem:prefix}(i). Bridge values exceed $2r\ge\max f_i$, so $f$ is a filter with values in $[1,3r-1]$. In degree one, Lemmas~\ref{lem:cycles} and~\ref{lem:read}(iii) give $\PH_1(f)=\{[\omega(i),\infty)\}_i=B^{(r)}_1$. In degree zero, Lemma~\ref{lem:pieces} with $t_*=2r+1$ shows that the left endpoints below $2r+1$ are $\alpha(1),\dots,\alpha(r)$, that is, $1,\dots,r$, and that there are no right endpoints below $2r+1$. At times $s\ge2r+1$ only bridges enter, and an edge between existing vertices creates no new component, so there are no further left endpoints. For $k\ge2$, the bridges incident to the block with label $k$ are $e_{\eta^\alpha_k}$, entering at $2r+k-1$, and bridges $e_{\eta^\alpha_j}$ with $j>k$, entering later. The other endpoint of $\eta^\alpha_k$ has label less than $k$, and the blocks with labels $1,\dots,k-1$ are connected by the bridges $e_{\eta^\alpha_j}$, $2\le j\le k-1$, which enter before $2r+k-1$: these are $k-2$ distinct edges inside the subtree spanned by $\alpha^{-1}(\{1,\dots,k-1\})$, hence all of its edges. By the reformulation in Step~3, Lemma~\ref{lem:elder} therefore gives the interval $[k,2r+k-1)$, and the interval born at $1$ never ends because no block has a smaller label. Hence $\PH(f)=B^{(r)}$.

\emph{Step 5: topology.} On the fiber, the map $f\mapsto\bigl((\min f_i,\max f_i)_i,(f(e_\eta))_\eta\bigr)$ is continuous with finite image, hence locally constant, and by Steps~1--3 the sets $\Upsilon_{\alpha,\omega}$ are its nonempty level sets. They are therefore disjoint, open and closed, and by Step~4 they cover the fiber, which proves~(i). Restriction to the cycles and extension by the prescribed bridge values are continuous and mutually inverse on $\Upsilon_{\alpha,\omega}$, which proves the first assertion of~(ii); the rest of~(ii) follows from Propositions~\ref{prop:circle} and~\ref{prop:mobius}, the factors being nonempty and connected. Part~(iii) follows because a space that is a finite disjoint union of open connected subsets has those subsets as components, and homology is additive over them.

\emph{Step 6: lower-star filters.} On $\Ghat_\Gamma$, with $f=f_x$, write $\Ghat_t$ for the sublevel complexes and note that $\max_{v\in T_i}x_v=\max_{\sigma\in T_i}f_x(\sigma)$ and $\min_{v\in T_i}x_v=\min_{\sigma\in T_i}f_x(\sigma)$; Lemma~\ref{lem:cycles} applies to $\Ghat_\Gamma$ because its first Betti number is $r$. The vertices $w_\eta$ and their two edges play the role of the bridges; an edge at $w_\eta$ has value $\max(x_{w_\eta},x_u)=x_{w_\eta}$ as soon as $x_{w_\eta}$ exceeds the value of the triangle vertex $u$. In Step~1, for $t\ge2r$ every triangle vertex is present and Lemma~\ref{lem:components2} gives $\dim H_0(\Ghat_t)=r-\#\{\eta:x_{w_\eta}\le t\}$, so the values $x_{w_\eta}$ are $2r+1,\dots,3r-1$, each taken once. Steps~2 and~3 then hold with $e_\eta$ replaced by the path through $w_\eta$, because $\Ghat_{<2r+1}$ contains no $w_\eta$ and no edge at one, and vertices of value less than $k\le r$ are triangle vertices. In Step~4, a vertex $w_\eta$ entering at time $s\ge2r+1$ enters together with both of its edges, joined to vertices already present, so it creates no left endpoint and merges two components exactly as a bridge does. Lemma~\ref{lem:hexagon} replaces $X_{T_i}(\alpha(i),\omega(i))\cap\Low_I(T_i)$ by $Y(\alpha(i),\omega(i))$, and the argument of Step~5 applies to the map $x\mapsto((\min x|_{T_i},\max x|_{T_i})_i,(x_{w_\eta})_\eta)$, which proves~(iv).
\end{proof}

\begin{corollary}[Paths]\label{cor:counts}
If $\Gamma$ is a path, the fiber of $G_\Gamma$ over $B^{(r)}$ has exactly $N_r=2^{r-1}r!$ components and $\beta_q=N_r\binom rq$; the same holds for the lower-star fiber of $\Ghat_\Gamma$ when the cycles are triangles. For $r=2,\dots,7$, $N_r=4,24,192,1920,23040,322560$. For $r=2$ the Betti numbers are $(\beta_0,\beta_1,\beta_2)=(4,8,4)$.
\end{corollary}

\begin{proof}
Combine Theorem~\ref{thm:generic}(iii)--(iv) with Lemma~\ref{lem:prefix}(iii).
\end{proof}

Theorem~\ref{thm:C} is Theorem~\ref{thm:generic} together with Lemma~\ref{lem:prefix}(iii). The factor $r!$ counts the assignments $\omega$ of degree-one births, which are unconstrained, and $c(\Gamma)$ counts the assignments $\alpha$ of degree-zero births allowed by the elder rule.

\section{The special barcode of Conjecture~1}\label{sec:special}

Theorems~\ref{thm:A}--\ref{thm:C} are now compared with the barcode $D^K$ of Conjecture~1 of~\cite{LHP}. For a finite connected complex $K$, $D^K$ has the single interval $[1,\infty)$ in degree zero, $\beta_q(K)=\dim H_q(K;\kk)$ intervals $[2,\infty)$ in each degree $q\ge1$, and no finite intervals; Conjecture~1 predicts that $\PH_K^{-1}(D^K)$ and $K$ have the same Betti numbers. Two facts are recorded: on connected graphs the fiber over $D^K$ is homotopy equivalent to $K$, and in general the Betti-number statement cannot be upgraded to a homotopy equivalence. Throughout, $I$ contains $[1,2]$, as in~\cite{LHP}.

\subsection{Acyclic complexes}\label{ssec:acyclic}
When $K$ has the homology of a point over $\kk$, the fiber over $D^K$ is contractible, whatever the homotopy type of $K$.

\begin{proposition}[Acyclic complexes]\label{prop:acyclic}
Let $K$ be a finite connected simplicial complex with $\widetilde H_*(K;\kk)=0$. Then $\PH_K^{-1}(D^K)$ is contractible.
\end{proposition}

\begin{proof}
Here $D^K$ consists of the single interval $[1,\infty)$ in degree zero. For $f$ in the fiber, Lemma~\ref{lem:read}(i) in degree zero shows that $K^f_t$ is empty for $t<1$ and nonempty for $t\ge1$, so $\min f=1$. For such $f$ and $\kappa\in[0,1]$ put $\mathrm{sc}_\kappa(f)=1+\kappa(f-1)$; it is a convex combination of $f$ and the constant filter $1$, hence a filter, with values in $[1,\max f]\subseteq I$. For $\kappa>0$, the sublevel complex of $\mathrm{sc}_\kappa(f)$ at $t$ is $K^f_{1+(t-1)/\kappa}$, so $V_q(\mathrm{sc}_\kappa(f))$ is obtained from $V_q(f)$ by the increasing affine reparametrization $t\mapsto1+(t-1)/\kappa$, which fixes $1$; hence $\PH(\mathrm{sc}_\kappa(f))=D^K$. For $\kappa=0$, $\mathrm{sc}_0(f)$ is the constant filter $1$, whose sublevel complexes are $\varnothing$ for $t<1$ and $K$ for $t\ge1$; since $K$ is connected and $\kk$-acyclic, its barcode is $D^K$. The map $(f,\kappa)\mapsto\mathrm{sc}_\kappa(f)$ is continuous, so it contracts the fiber to the constant filter.
\end{proof}

\begin{example}[Pseudo-projective plane]\label{ex:moore}
Let $K$ be the following triangulation of the pseudo-projective plane of order three, the space obtained from a disk by attaching its boundary to a circle by a map of degree three. Its vertices are $y_0,y_1,y_2$, $x_0,\dots,x_8$ and $c$, with indices of $x$ modulo $9$ and of $y$ modulo $3$, and its $27$ triangles are
\[
\{c,x_i,x_{i+1}\},\qquad \{x_i,x_{i+1},y_{i+1}\},\qquad \{x_i,y_i,y_{i+1}\}\qquad(i\in\Z/9).
\]
The first nine triangles form a disk, the cone from $c$ over the $9$-cycle $x_0\cdots x_8$. For each $i$, the two triangles $\{x_i,x_{i+1},y_{i+1}\}$ and $\{x_i,y_i,y_{i+1}\}$ form a square with top side $x_ix_{i+1}$ and bottom side $y_iy_{i+1}$; together these squares form the mapping cylinder of the simplicial map $x_i\mapsto y_i$, which wraps the $9$-cycle three times around the $3$-cycle $y_0y_1y_2$. Hence $K$ is the disk with its boundary attached to the $3$-cycle by a map of degree three. No two of these triangles have the same vertex set, so $K$ is a simplicial complex; it has $13$ vertices, $39$ edges and Euler characteristic $1$. Its cellular chain complex, with one cell in each of the dimensions $2,1,0$, is $0\to\Z\xrightarrow{\ 3\ }\Z\xrightarrow{\ 0\ }\Z\to0$, so $H_1(K;\Z)\cong\Z/3$ and $H_2(K;\Z)=0$. With coefficients in a field $\kk$ whose characteristic is not three, multiplication by $3$ is invertible and $\widetilde H_*(K;\kk)=0$~\cite[Section~3.A]{Hatcher}; this holds for instance for $\kk=\F_2$ or $\kk=\mathbb Q$. Its fundamental group is $\Z/3$, so $K$ is not contractible. By Proposition~\ref{prop:acyclic}, $\PH_K^{-1}(D^K)$ is contractible: it has the Betti numbers of $K$, as Conjecture~1 predicts, but not its homotopy type.
\end{example}

\subsection{Connected graphs}\label{ssec:graphDK}
For graphs the acyclic subcomplexes are trees, which are contractible, and the Betti-number statement does upgrade to a homotopy equivalence.

\begin{proposition}[Connected graphs]\label{prop:graphDK}
Let $K$ be a finite connected graph. Then $\PH_K^{-1}(D^K)\simeq K$ for every field $\kk$. In particular its homology vanishes above degree one.
\end{proposition}

\begin{proof}
If $K$ is a tree, it is contractible and $\kk$-acyclic, and Proposition~\ref{prop:acyclic} applies. Assume $\beta_1(K)\ge1$ and write $\Xi=\PH_K^{-1}(D^K)$.

\emph{Truncation.} For $\kappa\in[0,1]$ let $\psi_\kappa(y)=y$ for $y\le2$ and $\psi_\kappa(y)=2+(1-\kappa)(y-2)$ for $y\ge2$, and put $\mathrm{tr}_\kappa(f)=\psi_\kappa\circ f$. Each $\psi_\kappa$ is nondecreasing and maps $I$ into $I$, so $\mathrm{tr}_\kappa(f)$ is a filter, and $(f,\kappa)\mapsto\mathrm{tr}_\kappa(f)$ is continuous. For $\kappa<1$, $\psi_\kappa$ is strictly increasing and fixes $1$ and $2$; the sublevel complex of $\mathrm{tr}_\kappa(f)$ at $\psi_\kappa(t)$ is that of $f$ at $t$, so $\mathrm{tr}_\kappa(f)$ has the barcode of $f$ with endpoints moved by $\psi_\kappa$, that is, the barcode $D^K$. For $\kappa=1$, $\mathrm{tr}_1(f)=\min(f,2)$ has the sublevel complexes of $f$ below $2$ and the complex $K$ from $2$ on. Let $f\in\Xi$, $t\ge2$, and $t'\ge\max f$, so that $K^f_{t'}=K$. All intervals of $D^K$ are essential and begin at $1$ or $2$, so Lemma~\ref{lem:read}(i)--(ii) gives $\dim H_q(K^f_t)=\dim H_q(K)=\rk(H_q(K^f_t)\to H_q(K))$, the common value being the number of intervals of $D^K_q$; hence the inclusion $K^f_t\subseteq K$ induces isomorphisms in homology. These isomorphisms for $t\ge2$, together with the identity for $t<2$, form an isomorphism $V_q(f)\cong V_q(\mathrm{tr}_1f)$ for every $q$, so $\mathrm{tr}_1(f)\in\Xi$. The maps $\mathrm{tr}_\kappa$ fix $\Xi_{\le2}=\{f\in\Xi:\max f\le2\}$ pointwise, so $\Xi_{\le2}$ is a strong deformation retract of $\Xi$. This step is the graph case of the first step of~\cite{Jin}.

\emph{Order complex.} Let $\cA(K)$ be the poset of subtrees of $K$, that is, nonempty connected subgraphs without cycles; they are proper because $\beta_1(K)\ge1$. We claim $\Xi_{\le2}=X_{\cA(K)}(1,2)$. If $f\in\Xi_{\le2}$, then $\min f=1$, and for $t\in[1,2)$ the complex $K_t$ is nonempty, connected and has $H_1(K_t)=0$ by Lemma~\ref{lem:read}(i), so it is a subtree; since $H_1(K_t)=0\ne H_1(K)$ forces $K_t\ne K$ for every $t<2$, and $\max f\le2$, one has $\max f=2$. Conversely, for $f\in X_{\cA(K)}(1,2)$ the complex $K_t$ is empty for $t<1$, a tree for $1\le t<2$ and $K$ for $t\ge2$. Inclusions of nonempty connected graphs are isomorphisms on $H_0$, and $H_1$ is zero before $2$ and $H_1(K)$ from $2$ on, so Lemma~\ref{lem:read}(iii) gives $\PH(f)=D^K$. By Lemma~\ref{lem:twolevel}, $\Xi_{\le2}\cong|\Delta(\cA(K))|$.

\emph{Comparison with $K$.} The map $\cF(K)\to\cA(K)$, $\sigma\mapsto\bar\sigma$, preserves order, and the preimage of $\cA(K)_{\le A}$ is $\cF(A)$, whose order complex $\sd A$ is contractible because $A$ is a tree. Quillen's fiber lemma~\cite[Proposition~1.6]{Quillen} gives $|\Delta(\cA(K))|\simeq|\sd K|\cong K$. Hence $\Xi\simeq\Xi_{\le2}\simeq K$.
\end{proof}

For a cycle $C$, $D^C=D(1,2)$ and $\Xi_{\le2}=\Xi=X_C(1,2)$ by Lemma~\ref{lem:cyclechar}, so Proposition~\ref{prop:circle} is the case $K=C$ of Proposition~\ref{prop:graphDK}. Theorems~\ref{thm:A}--\ref{thm:C} and Proposition~\ref{prop:graphDK} together locate the failure of the graph conjecture of~\cite{LHP}: the vanishing holds for the barcode $D^K$, while for $r\ge2$ Theorems~\ref{thm:A}--\ref{thm:C} produce higher homology from barcodes with finite degree-zero intervals that end after the cycle births.

\subsection{Status of Conjecture~1}\label{ssec:status}
For $r\ge2$, the barcodes of Theorems~\ref{thm:A}--\ref{thm:C} have finite intervals, so Conjecture~1 itself is not addressed by them; for $r=1$ they reduce, after normalization, to the barcode $D^C$ of a single cycle, which is covered by Proposition~\ref{prop:graphDK}. Jin's manuscript proposes a proof over $\F_2$ for connected complexes~\cite{Jin}: after the truncation used above, the retract is identified with the order complex of nonempty $\F_2$-acyclic subcomplexes, and a homological poset fiber theorem~\cite{BWW} compares it with the face poset. To our knowledge the manuscript has not appeared in a refereed venue. Example~\ref{ex:moore} shows that its homological conclusion cannot be replaced by a homotopy equivalence for general complexes, and Proposition~\ref{prop:graphDK} shows that it can for graphs.

\section{Exact computational controls}\label{sec:computations}

The theorems above concern the whole, uncountable fibers and are proved without computation. The exact finite checks below test the characterizations independently of the proofs. All arithmetic is exact: values are integers or rationals and ranks are computed over $\F_2$ by bit operations. The code is archived at Zenodo~\cite{Code}; the functions \texttt{grid\_scans}, \texttt{order\_complexes}, \texttt{product\_model} and \texttt{prefix\_counts} of its module \texttt{lhp\_fibers.checks} perform the checks of Sections~\ref{ssec:scans}, \ref{ssec:ordercomplex} and~\ref{ssec:prefixcounts}, and each compares its outcome with the values stated below.

\subsection{Exhaustive scans on finite grids}\label{ssec:scans}
Each scan enumerates every assignment of grid values to the simplices (or, for lower-star filters, to the vertices) of the graphs of Example~\ref{ex:dumbbell} and Construction~\ref{con:sub} with $r=2$, keeps those satisfying the face condition, computes the full barcode, and compares the accepted set with the predicted one. The acceptance test computes persistence directly and does not assume that bridges are forced or that fibers factor. Barcodes were computed by union--find with the elder rule and, on the first grid, also by boundary-matrix reduction; the two agreed on all $34{,}766$ filters.

\begin{center}
\begin{tabular}{@{}llrrr@{}}
\toprule
Model and target & Grid & Examined & Accepted & Predicted\\
\midrule
all filters, $D^{(2)}(1,2,3)$ & $\{1,2,3\}$ & $34{,}766$ & $81$ & $9^2$\\
all filters, $D^{(2)}(1,2,3)$ & $\{1,\tfrac32,2,3\}$ & $869{,}334$ & $900$ & $30^2$\\
all filters, $B^{(2)}$ & $\{1,\dots,5\}$ & $11{,}525{,}491$ & $2{,}934$ & $2(30^2+63\cdot9)$\\
lower-star, $D^{(2)}(1,2,3)$ & $\{1,\tfrac32,2,3\}$ & $16{,}384$ & $144$ & $12^2$\\
lower-star, $B^{(2)}$ & $\{1,\dots,5\}$ & $78{,}125$ & $504$ & $2(12^2+18\cdot6)$\\
\bottomrule
\end{tabular}
\end{center}

For the full filters, ``Examined'' counts the assignments satisfying the face condition. The predicted numbers are products of the numbers of grid points of single-triangle fibers, obtained by a separate scan of one triangle; in every row the accepted set coincides with the predicted product set, piece by piece for $B^{(2)}$, and the bridge, respectively the new vertex, always has the forced value. A separate CUDA implementation, run on an NVIDIA GeForce RTX 3050 Laptop GPU with CuPy~14.2.0, scanned all $3^{13}+4^{13}=68{,}703{,}187$ assignments of the first two rows, including those violating the face condition, and returned the same accepted sets.

\subsection{Order complexes and the product model}\label{ssec:ordercomplex}
The second group of checks concerns the combinatorial models of Section~\ref{sec:cycle}. For an $n$-cycle $C$ with $n=3,4,5,6$, the order complexes $\Delta(P(C))$ have face vectors $(9,21,12)$, $(16,64,80,32)$, $(25,150,305,260,80)$ and $(36,300,876,1188,768,192)$, and $\F_2$-Betti numbers $(1,1,0,\dots,0)$, as Proposition~\ref{prop:circle} predicts. For the triangle $T$, every edge of $\Delta(P(T))$ lies in one or two triangles, the vertex links are six arcs and three circles, the boundary consists of six edges forming one circle, and the Euler characteristic is $0$, as in the proof of Proposition~\ref{prop:mobius}. The product cell complex $\Delta(P(T))\times\Delta(P(T))$ has $(81,378,657,504,144)$ cells in degrees $0,\dots,4$, boundary ranks $(80,296,360,144)$ over $\F_2$, and Betti numbers $(1,2,1,0,0)$.

\subsection{Connected-prefix counts}\label{ssec:prefixcounts}
The last group checks the elder-rule step of Theorem~\ref{thm:generic} directly. For $r\le6$, every pair consisting of a labeling of the cycle minima and a bijection from bridges to $\{2r+1,\dots,3r-1\}$ was tested on a chain of triangles, with fixed cycle maxima and a fixed point of each cycle fiber, by computing the full barcode by matrix reduction. The accepted pairs number $1,2,4,8,16,32$, which equals $c(\Gamma)=2^{r-1}$; for stars with $r=4,5,6$ they number $12,48,240=2(r-1)!$. The acceptance test is the barcode itself, not the connected-prefix criterion.

\section*{Data availability}
The code for Section~\ref{sec:computations}, the outputs of a reference run, and the program and execution record of the CUDA run are archived at Zenodo~\cite{Code}, \url{https://doi.org/10.5281/zenodo.24706703}. The core checks use only the Python standard library.

\end{document}